\documentclass[preprint, 11pt]{elsarticle}

\usepackage{amssymb}
\usepackage{amsthm}
\usepackage{lineno}
\usepackage{amsmath}
\usepackage[utf8]{inputenc}
\usepackage{enumerate}
\usepackage{color}
\usepackage{graphicx}
\usepackage{float} 
\usepackage{epstopdf}
\usepackage{subcaption}
\usepackage{esint}

\newtheorem{lemma}{Lemma}[section]
\newtheorem{theorem}[lemma]{Theorem}

\newtheorem{corollary}[lemma]{Corollary}
\newtheorem{proposition}[lemma]{Proposition}
\newtheorem{remark}{Remark}[section]

\usepackage{geometry}
\usepackage[figuresright]{rotating}
\usepackage[colorlinks=true]{hyperref}
\numberwithin{equation}{section}
\usepackage{etoolbox}
\patchcmd{\keyword}{\textit{Keywords: }}{\textbf{Keywords: }}{}{}

\makeatletter
\def\ps@pprintTitle{%
  \let\@oddhead\@empty
  \let\@evenhead\@empty
  \def\@oddfoot{\reset@font\hfil\thepage\hfil}%
  \let\@evenfoot\@oddfoot}
\makeatother

\begin{document}

\begin{frontmatter}




\title{Blow-up profiles for the parabolic--elliptic Keller--Segel--Patlak system with nonlinear sensitivity in dimensions $n \ge3$}


\author[label1]{Yifeng Xiong}
\author[label1]{Shouming Zhou\corref{cor1}}
\ead{zhoushouming76@163.com}
\author[label2,label3]{Chunlai Mu}

\address[label1]{School of Mathematical Sciences, Chongqing Normal University, Chongqing 401331, China.}
\address[label2]{College of Mathematics and Statistics, Chongqing University, Chongqing 401331, China.}
\address[label3]{Innovation Center for Mathematical Analysis of Fluid and Chemotaxis, Chongqing University, Chongqing 401331, China.}

\cortext[cor1]{Corresponding author.}

\begin{abstract}
This paper is concerned with space-time estimates, the final blow-up profile, and type I and type II blow-up of radially nonincreasing solutions with nonconstant initial data to the high-dimensional parabolic--elliptic Keller--Segel--Patlak system with a nonlinear chemotactic term $-\nabla\cdot(u^m\nabla v)$ for $m\ge1$.
When the solution of this model blows up in finite time $T$, we show that blow-up occurs only at the origin and establish the two-sided estimate $c(u^{-m}(0,t)+|x|^2)^{-1/m}\le u(x,t)\le C(u^{-m}(0,t)+|x|^2)^{-1/m}$, which gives $c|x|^{-2/m}\le u(x,T)\le C|x|^{-2/m}$ for the final profile.
Moreover, we obtain the existence of the limit $\lim_{x\to0}|x|^{2/m}u(x,T)=L\in(0,\infty)$.
For type I blow-up, we derive a two-sided space-time estimate of the form $c(T-t+|x|^2)^{-1/m}\le u(x,t)\le C(T-t+|x|^2)^{-1/m}$.
We also show that in this case $u$ is asymptotic to a nonflat backward self-similar solution as $(x,t)\to(0,T)$.
Furthermore, blow-up is automatically type I whenever $3\le n<2+4/m+4/\sqrt m$ or the averaged mass function is nondecreasing in time.
Finally, we find that $\lim_{t\to T}(T-t)^{1/m}\|u(\cdot,t)\|_{L^\infty(\mathbb R^n)}$ exists in $(0,\infty]$ and that the blow-up is type II if and only if $L=\bigl((2/m)(n-2/m)\bigr)^{1/m}$.
These results extend earlier work on the classical Keller--Segel system \cite{BZ2025,CS2026,MS2011,SW2019} to the case of nonlinear sensitivity $m>1$.
Even for $m=1$, our results in the whole space resolve three open problems raised in \cite{CS2026,SW2019} concerning single-point blow-up, the sharp final profile, and type I blow-up when the averaged mass function is nondecreasing in time.
\end{abstract}


\end{frontmatter}


\section{Introduction}
In this article, we consider radially symmetric solutions of the parabolic--elliptic Keller--Segel--Patlak system with nonlinear sensitivity
\begin{equation}\label{eq:1.1}
\left\{
\begin{aligned}
&u_t = \Delta u - \nabla \cdot \left(u^m \nabla v\right), & & x\in\mathbb{R}^n,\ t>0,\\
&0=\Delta v + u , & & x\in\mathbb{R}^n,\ t>0,\\
&u(x,0) = u_0(x), & & x\in\mathbb{R}^n,\ t=0,
\end{aligned}
\right.
\end{equation}
where $n\ge3$, $m\ge1$, and $u=u(x,t)$ stands for the cell density while $v=v(x,t)$ represents the signal concentration. The initial data satisfy
\begin{equation}\label{eq:1.3}
\begin{split}
&0\le u_0\in L^\infty(\mathbb{R}^n), u_0\not\equiv\mathrm{const}, u_0 \text{ is radially symmetric and nonincreasing with respect to }|x|.
\end{split}
\end{equation}

For $m=1$, equation \eqref{eq:1.1} is a parabolic--elliptic version of the classical Keller--Segel chemotaxis system, in which the cells are attracted by the chemical substance they produce \cite{JL1992,KS1970}. The system also describes the gravitational interaction of particles, where $v$ is the Newtonian potential of the mass distribution $u$ \cite{BiZ2019}. In the two-dimensional case, nonnegative initial data satisfying $\int_{\mathbb R^2}u_0(x)\,dx<8\pi$ give rise to globally regular solution behavior, while unboundedness phenomena may appear in the complementary case where $\int_{\mathbb R^2}u_0(x)\,dx\ge8\pi$ \cite{BCM2008,BDP2006,NS2013}.
This critical mass dichotomy disappears for $n\ge3$, and problem \eqref{eq:1.1} admits both globally bounded solutions and finite-time blow-up solutions \cite{BKP2019,HMV1998,S2005,S2013}. In particular, radial backward self-similar blow-up solutions with final profile $U(x):=\lim_{t\to T}u(x,t)$ of the form $L|x|^{-2}$ for $x\ne0$ were constructed by Herrero, Medina and Vel\'azquez \cite{HMV1998} for $n=3$ and by Senba \cite{S2005} for $n\ge3$.
For more general radially nonincreasing blow-up solutions in a ball and in the whole space, Souplet and Winkler \cite{SW2019} obtained two-sided bounds of order $|x|^{-2}$ for the final profile $U(x)$ under suitable assumptions.
Later on, Bai and Zhou \cite{BZ2025} addressed the question raised in \cite{SW2019} by proving that $\lim_{x\to0}|x|^2U(x)=L \in [0,\infty)$ for radially nonincreasing solutions in $\mathbb R^n$ with blow-up set $\{0\}$, provided that $
\lim_{|x|\to\infty}|x|^{2-n}\int_{|y|\le |x|}u_0(y)\,dy\in[0,\infty]$.
In the case of radial type I blow-up at a single point, self-similar asymptotics were known on the microscopic scale $|x|\le O(\sqrt{T-t})$ as $t\to T$ (see \cite{GMS2011} for the whole space case and \cite{GP2004} for a class of radial solutions in a ball).
For radially nonincreasing type I blow-up solutions in $\mathbb R^n$ with blow-up set $\{0\}$, Chabi and Souplet \cite{CS2026} extended these asymptotics to the full macroscopic scale for $n\ge3$, showing that there exists a nonflat backward self-similar solution $V$ such that $u(x,t)=(1+o(1))V(x,t)$ as $(x,t)\to(0,T)$.
As a consequence, they obtained the two-sided space-time estimate $c\le (T-t+|x|^2)u(x,t)\le C$ in $B_1\times[T/2,T)$, with the upper bound already established by Souplet and Winkler \cite{SW2019}, and the sharp final profile $\lim_{x\to0}|x|^2U(x)=L\in(0,\infty)$.
Furthermore, when $3\le n\le9$, the type I blow-up assumption is automatic for radially nonincreasing solutions in $\mathbb R^n$ with a single blow-up point \cite{CS2026,MS2011}.

In generalized Keller--Segel models, the linear taxis term $-\nabla\cdot(u\nabla v)$ is replaced by $-\nabla\cdot(\psi(u)\nabla v)$ with a density-dependent sensitivity $\psi$ to account for crowding and volume-filling effects in cell migration \cite{HP2009,PH2002}.
Such models also arise in the limit $N\to\infty$ as nonlinear mean field Fokker--Planck equations for $N$ interacting particles described by generalized Langevin equations with constant diffusion and density-dependent mobility \cite{C2008}.
In particular, a power-law mobility coupled with the Poisson equation directly yields the parabolic--elliptic structure of \eqref{eq:1.1} with chemotactic term ${-\nabla\cdot(u^m\nabla v)}$ \cite[Sections 2.4 and 3.4]{C2008}.
Motivated by this, Montaru \cite{M2013} studied \eqref{eq:1.1} for $n\ge3$ and $m=2/n$ in a ball $B_R=B_R(0)\subset\mathbb R^n$ with $\partial_\nu u-u^m\partial_\nu v=0$ and $v=0$ on $\partial B_R$.
He proved that there exists a critical mass $\overline M>0$ such that radial solutions exist globally and converge to a regular steady state if $\int_{B_R}u_0\,dx\le\overline M$, whereas they blow up in finite time if $\int_{B_R}u_0\,dx>\overline M$.
In addition, Winkler and Djie \cite{WD2010} investigated the following quasilinear system with homogeneous Neumann boundary conditions
\begin{equation}\label{eq:1}
\left\{
\begin{alignedat}{3}
&u_t=\nabla\cdot\bigl(\phi(u)\nabla u\bigr)-\nabla\cdot\bigl(\psi(u)\nabla v\bigr),
&&\qquad x\in B_R, &&\quad t>0,\\
&0=\Delta v-\mu+u,\quad \mu=\fint_{B_R}u\,dx,
&&\qquad x\in B_R, &&\quad t>0,\\
&\partial_\nu u=\partial_\nu v=0,
&&\qquad x\in\partial B_R, &&\quad t>0,\\
&u(x,0)=u_0(x),
&&\qquad x\in B_R, &&\quad t=0.
\end{alignedat}
\right.
\end{equation}
When $\phi(s)=(s+1)^{-p}$ and $\psi(s)=s(s+1)^{q-1}$ with $p\ge0$ and $q\in\mathbb R$, they showed that all solutions are global and bounded if $p+q<2/n$, whereas there exist radial solutions blowing up in finite time if $p+q>2/n$ and $q>0$.
More recently, for general $\phi,\psi\in C^2([0,\infty))$ with $\phi>0$, $\psi\ge0$ and $\psi(0)=0$, Ding and Winkler \cite{DW2024} used the asymptotic behavior of $I(s):=\psi(s)/(s^{2/n}\phi(s))$, $s>0$, as $s\to\infty$ to derive boundedness and blow-up criteria for radially nonincreasing solutions of \eqref{eq:1}.
They established global existence and boundedness if $\lim_{s\to\infty}I(s)=0$, or if $\limsup_{s\to\infty}I(s)<\infty$ and the initial mass is sufficiently small.
By contrast, if $\liminf_{s\to\infty}I(s)>0$, they proved the existence of solutions blowing up in finite or infinite time at every sufficiently large mass level.
For \eqref{eq:1} with $\phi\equiv1$ and $\psi(s)\sim s^m$ as $s\to\infty$, these results give global boundedness if $m<2/n$, whereas blow-up solutions exist for every sufficiently large initial mass if $m\ge2/n$, with a critical mass phenomenon at $m=2/n$.
Moreover, Cao and Fuest \cite{CF2025} established finite-time blow-up results in the supercritical regime for the corresponding fully parabolic quasilinear system.
In our whole space problem \eqref{eq:1.1}, we have $m>2/n$, and finite-time blow-up indeed occurs for suitably large initial data (see Proposition \ref{p3.4}).

Souplet and Winkler \cite{SW2019} compared the final blow-up profile of the classical Keller--Segel system with that of the quadratic semilinear heat equation $z_t=\Delta z+z^2$. Inspired by this, we substitute $\Delta v=-u$ into the first equation of \eqref{eq:1.1} to obtain $u_t=\Delta u+u^{m+1}-mu^{m-1}\nabla v\cdot\nabla u$. The elliptic equation implies that $v$ is radially nonincreasing, so for radially nonincreasing $u$ the last term is nonpositive and vanishes at the origin by symmetry. Omitting this nonpositive term leads to the semilinear heat equation $z_t=\Delta z+z^{m+1}$ in $\mathbb R^n$. For this scalar heat equation, Vel\'azquez \cite{V1992} (see also Chabi and Souplet \cite{CSheat2025}) showed that in the Sobolev subcritical range $0<m<4/(n-2)$ with $n\ge3$, if $z(\cdot,0)$ satisfies \eqref{eq:1.3} and $z$ blows up at a finite time $T_z$, then
\begin{equation}\label{1.00}
z(x,T_z)=(1+o(1))\left(\frac{8(m+1)\bigl|\log |x|\bigr|}{m^2|x|^2}\right)^{\frac{1}{m}},
\qquad\text{as }x\to0.
\end{equation}
However, for the classical Keller--Segel system under the assumptions of \cite{BZ2025,CS2026,SW2019}, no such logarithmic factor appears in the final profile. Motivated by this contrast, we ask how chemotaxis affects the final blow-up profile and how this effect depends on the nonlinearity of the sensitivity function.
More specifically, for $m>1$, does the final profile of solutions to \eqref{eq:1.1} still satisfy two-sided bounds of order $|x|^{-2/m}$ and admit a sharp asymptotic limit, as in the classical case $m=1$, and in which dimensions is blow-up automatically type I?

In the whole space problem \eqref{eq:1.1}, we derive space-time estimates near blow-up and investigate how the order of the singularity in the final profile depends on the nonlinear sensitivity index $m$.
Let $T=T(u_0)$ denote the maximal existence time of the solution to \eqref{eq:1.1}. For $T<\infty$, the blow-up set $B(u_0)$ of $(u,v)$ is defined by
\[
B(u_0):=\left\{x_0\in \mathbb{R}^n;\, u(x_j,t_j)+|\nabla v(x_j,t_j)|\to\infty \text{ for some sequence } (x_j,t_j)\to(x_0,T)\right\}.
\]

Our first main result reads as follows.
\begin{theorem}\label{t1.1}\label{t1.3}
Let $n\ge3$ and $m\ge1$, and let $u_0$ satisfy \eqref{eq:1.3}. If $T<\infty$, then $ B(u_0)=\{0\}$, and there exists $C>0$ such that
\begin{equation}\label{eq:1.7}
u(x,t)\le C\left(u^{-m}(0,t)+|x|^2\right)^{-\frac{1}{m}},\qquad 0<|x|\le1,\quad 0<t<T.
\end{equation}
In particular,
\begin{equation}\label{eq:1.4}
u(x,t)\le C|x|^{-\frac{2}{m}},\qquad 0<|x|\le1,\quad 0<t<T.
\end{equation}
Moreover, the limit $U(x):=\lim_{t\to T}u(x,t)$ exists locally uniformly in $\mathbb R^n\setminus\{0\}$, and $u(\cdot,t)\to U$ in $L^1(B_1)$. The upper bound of $U$ is
\begin{equation}\label{eq:1.5}
U(x)\le C|x|^{-\frac 2m},\qquad 0<|x|\le1.
\end{equation}
In addition, if the blow-up is type I, namely $\sup_{T/2\le t<T}(T-t)^{1/m}\|u(\cdot,t)\|_{L^\infty(\mathbb{R}^n)}<\infty$, then there exists $C>0$ such that
\begin{equation}\label{eq:1.9}
u(x,t)\le C\left(T-t+|x|^2\right)^{-\frac{1}{m}},\qquad 0<|x|\le1,\quad \frac T 2\le t<T.
\end{equation}
\end{theorem}

To obtain the upper bound, Souplet and Winkler \cite{SW2019} introduced the averaged mass $w(r,t)=r^{-n}\int_0^r s^{n-1}u(s,t)\,ds$ and the auxiliary function $J=w_r+\varepsilon r w^{2}$.
In view of the nonlinear chemotactic term in \eqref{eq:1.1}, we naturally introduce $J=w_r+\varepsilon r w^{m+1}$. Differentiating the equation for $w$ with respect to $r$ and using $u=nw+rw_r$, we obtain
\[
\widetilde P J=\varepsilon r w^{2m+1}
\left(m\varepsilon r^2w^m-2\right)
\left(m\left(\frac{u}{w}\right)^{m-1}-(m+1)\varepsilon\right),
\]
where $\widetilde P$ is a linear parabolic operator. When $m=1$, the last factor in  $\widetilde P J$ is $1-2\varepsilon>0$ for sufficiently small $\varepsilon$, whereas when $m>1$ in our equation \eqref{eq:1.1} its sign is not fixed. Consequently, the argument in \cite{SW2019} cannot be applied directly. To overcome this difficulty, we consider two cases according to the sign of $m\varepsilon r^2w^m-2$ and derive a nonlocal parabolic inequality for $J$ on $\{J>0\}$. When $\varepsilon r^2w^m\le 2/m$, we have $u/w=n-\varepsilon r^2w^m+rJ/w>n-2/m$, which ensures that the last factor is positive for sufficiently small $\varepsilon$ and hence $\widetilde P J\le0$.
When $\varepsilon r^2w^m>2/m$, using $u\le nw$ and integrating the identity $(w^{-m})_r=m\varepsilon r-mw^{-m-1}J$ over $(0,r)$, we obtain
\[
\begin{aligned}
\widetilde PJ\le mn^{m-1}\varepsilon r w^{2m+1} \left(m\varepsilon r^2w^m-2\right) \le 2m^2n^{m-1}\varepsilon r w^{3m+1}\int_0^r w^{-m-1}(s,t)J_+(s,t)\,ds.
\end{aligned}
\]
This, together with the nonpositive values of $J$ on the parabolic boundary, yields $J\le0$ by the maximum principle (see Section \ref{S3}).

\begin{remark}\label{r1.0}
\rm
Theorem \ref{t1.1} proves that $B(u_0)=\{0\}$ without assuming $B(u_0)\ne\mathbb R^n$, which resolves the open problem raised in \cite[Section 2, Remark (vii)]{SW2019} and \cite[Remark 3.1(i)]{CS2026} for all $m\ge1$.
Here the nonconstancy condition in \eqref{eq:1.3} is necessary, since a positive constant $u_0\equiv a$ gives the spatially homogeneous blow-up solution $u(x,t)=(a^{-m}-mt)^{-1/m}$ with $B(u_0)=\mathbb R^n$.
\end{remark}

Next, we establish the corresponding lower space-time bounds without any additional assumption on $u_0$ or the blow-up rate.
\begin{theorem}\label{t1.2}\label{t1.4}
Under the assumptions of Theorem \ref{t1.1}, the following assertions hold.

\noindent\textup{(i)} There exist $c,C>0$ such that
\begin{equation}\label{eq:1.11}
c\left(u^{-m}(0,t)+|x|^2\right)^{-\frac1m} \le u(x,t)\le C\left(u^{-m}(0,t)+|x|^2\right)^{-\frac1m},\qquad 0<|x|\le1,\quad \frac T2\le t<T.
\end{equation}
In particular,
\[
u(x,t)\ge c\left(T-t+|x|^2\right)^{-\frac1m},\qquad 0<|x|\le1,\quad \frac T2\le t<T,
\]
and
\begin{equation}\label{eq:1.6}
c|x|^{-\frac2m}\le U(x)\le C|x|^{-\frac2m},\qquad 0<|x|\le1.
\end{equation}
\textup{(ii)} If the blow-up is type I, then there exist $c,C>0$ such that
\begin{equation}\label{eq:1.12}
c\left(T-t+|x|^2\right)^{-\frac1m}\le u(x,t)\le C\left(T-t+|x|^2\right)^{-\frac1m},
\qquad 0<|x|\le1,\quad \frac T2\le t<T.
\end{equation}
\end{theorem}

The key step in the proof of Theorem \ref{t1.2}\textup{(i)} is to establish the lower bound $w(r,t)\ge c(w^{-m}(0,t)+r^2)^{-1/m}$ near $(0,T)$ without assuming that $w$ is nondecreasing in time.
Arguing by contradiction, we combine a doubling argument in time \cite{PQS2007} with rescaling to obtain a nontrivial nonnegative solution $V$ of the averaged mass equation \eqref{eq:3.5} on $(0,\infty)\times(-\infty,0]$ such that $y^{2/m}V(y,s)\le\varepsilon$ for $y\ge2$ and $s\le0$, where $\varepsilon>0$ is sufficiently small.
On the other hand, a comparison argument for the rescaled mass $y^nV$ shows that $V\equiv0$, which gives a contradiction.
Thus the lower bound for $w$ holds. The two-sided bounds for $w$ and radial monotonicity then yield a local lower bound for $u$, which we extend to $0<|x|\le1$ and $T/2\le t<T$ by comparison with an explicit subsolution (see Section \ref{S4}).

\begin{remark}
\rm For $m=1$, Theorem \ref{t1.2}\textup{(i)} removes the additional initial condition imposed in the whole-space case of \cite[Theorem 1.2(ii)]{SW2019} and \cite[Theorem 2.4 and Corollary 2.5]{CS2026}.
\end{remark}

The next result refines the two-sided estimates by establishing the sharp final blow-up profile.
\begin{theorem}\label{t1.6}
Under the assumptions of Theorem \ref{t1.1}, there exists $L\in(0,\infty)$ such that
\[
U(x)=(1+o(1))L|x|^{-\frac{2}{m}},\qquad\text{as }x\to 0.
\]
\end{theorem}

The key step in the proof of Theorem \ref{t1.6} is to apply the zero number property \cite{QS2007} to $2w/m+rw_r+2(t-T)w_t$ on a finite interval $(0,R)$.
Let $W(r)=\lim_{t\to T}w(r,t)$. Since $2w/m+rw_r+2(t-T)w_t\to r^{1-2/m}\left(r^{2/m}W(r)\right)'$ and the number of sign changes of $2w/m+rw_r+2(t-T)w_t$ on $(0,R)$ is uniformly bounded as $t\to T$, $\left(r^{2/m}W(r)\right)'$ does not change sign near zero. Thus $r^{2/m}W(r)$ is bounded and monotone near zero and admits a finite limit. Since $U$ is radially nonincreasing, comparison with averages on nearby annuli then gives
\[
\lim_{r\to0}r^{\frac 2 m}U(r)
=\left(n-\frac{2}{m}\right)\lim_{r\to0}r^{\frac 2 m}W(r)
=L\in[0,\infty),
\]
and Theorem \ref{t1.2}\textup{(i)} ensures that $L>0$.
\begin{remark}
\rm
\noindent\textup{(i)} In the classical case $m=1$, Theorem \ref{t1.6} yields the sharp final profile $U(x)=(1+o(1))L|x|^{-2}$ with $L\in(0,\infty)$ without the spatial infinity assumption of \cite{BZ2025} or the type I assumption of \cite{CS2026}, thereby answering the question in \cite[Remark 3.1(iii)]{CS2026}.

\noindent\textup{(ii)} In the Sobolev subcritical range $1\le m<4/(n-2)$, Theorem \ref{t1.6} gives $U(x)=(1+o(1))L|x|^{-2/m}$ as $x\to0$ for some $L>0$ under the assumptions of Theorem \ref{t1.1}. Comparing this with the final profile \eqref{1.00} of the semilinear heat equation $z_t=\Delta z+z^{m+1}$, we see that the logarithmic factor $|\log|x||^{1/m}$ is absent from $U$, and hence $U(x)/z(x,T_z)\to0$ as $x\to0$. Thus chemotaxis leads to a less singular final profile both in the classical case $m=1$ and in the case of nonlinear sensitivity $m>1$.
\end{remark}

Now, we show that finite-time blow-up of solutions to \eqref{eq:1.1} is automatically type I under a condition relating the space dimension $n$ to the nonlinear sensitivity index $m$.
\begin{theorem}\label{t1.7}
Let $m\ge1$ and $3\le n<2+4/m+4/\sqrt m$, and let $u_0$ satisfy \eqref{eq:1.3}. Assume that $T<\infty$. Then the blow-up is type I. More precisely, there exists $C>0$ such that
\begin{equation}\label{eq:1.13}
(T-t)^{\frac1m}\|u(\cdot,t)\|_{L^\infty(\mathbb R^n)}\le C,\qquad \frac T 2\le t<T.
\end{equation}
\end{theorem}
In particular, under the assumptions of Theorem \ref{t1.7}, the two-sided space-time estimate \eqref{eq:1.12} in Theorem \ref{t1.2}\textup{(ii)} holds automatically.

\begin{remark}
\rm
\noindent\textup{(i)} The dimension condition $3\le n<2+4/m+4/\sqrt m$ in Theorem \ref{t1.7} reduces to $3\le n\le9$ when $m=1$, which agrees with \cite{CS2026,MS2011}. Note also that $2+4/m+4/\sqrt m>3$ if and only if $1\le m<12+8\sqrt2$, so this range is empty when $m\ge12+8\sqrt2$.

\noindent\textup{(ii)} For the semilinear heat equation $z_t=\Delta z+z^{m+1}$ in $\mathbb R^n$ with initial data satisfying \eqref{eq:1.3}, finite-time blow-up is type I in the Sobolev subcritical range $0<m<4/(n-2)$ by \cite[Theorem 23.7]{QS2007}. Theorem \ref{t1.7} shows that for $1\le m<4/(n-2)$, this property still holds in the presence of chemotaxis. Moreover, for the chemotaxis system \eqref{eq:1.1}, the same conclusion extends to the Sobolev critical case and part of the supercritical range, namely $\max\{3,2+4/m\}\le n<2+4/m+4/\sqrt m$.
\end{remark}

If \eqref{eq:1.13} fails, the blow-up is said to be type II.
A natural question is whether the final profile determines the type of blow-up.
For the supercritical semilinear heat equation, Matano and Merle \cite[Theorems 3.1 and 3.2]{MM2009} characterized radial type II blow-up in terms of the behavior of the final profile near the origin.
To obtain a similar characterization for \eqref{eq:1.1}, let $W_*$ be the singular stationary solution of the averaged mass equation given by \eqref{eq:7.2}.
The $u$-component of the corresponding singular stationary solution of \eqref{eq:1.1} is $U_*(x):=nW_*(|x|)+|x|W_*'(|x|)=L_*|x|^{-2/m}$, where
\begin{equation}\label{eq:1.14}
L_*:=\left(\frac{2}{m}\left(n-\frac{2}{m}\right)\right)^{\frac1m}.
\end{equation}

\begin{theorem}\label{t1.8}
Under the assumptions of Theorem \ref{t1.1}, let $L\in(0,\infty)$ be given by Theorem \ref{t1.6}.
Then the limit
\begin{equation}\label{eq:1.15}
\lim_{t\to T}(T-t)^{\frac1m}\|u(\cdot,t)\|_{L^\infty(\mathbb R^n)}
\end{equation}
exists in $(0,\infty]$, and the following assertions are equivalent.

\noindent\textup{(i)} The blow-up is type II.\\
\noindent\textup{(ii)} $L=L_*$.\\
\noindent\textup{(iii)} The limit in \eqref{eq:1.15} is infinite.
\end{theorem}
In particular, for $m=1$, the blow-up is type II if and only if $L=2(n-2)$.
For $m=1$ and $n\ge11$, Theorem \ref{t1.8} and the construction of Hou, Qin, Song and Wang \cite{HQSW2026} give solutions with initial data satisfying \eqref{eq:1.3} that have distinct type II blow-up rates and the same final profile coefficient $L=2(n-2)$ (see Remark \ref{r7.1}).

In the proof of Theorem \ref{t1.8}, we consider the parabolic rescaling $w_\lambda(y,s)=\lambda^{2/m}w(\lambda y,T+\lambda^2s)$ as $\lambda\to0^+$.
By Theorem \ref{t1.6}, any subsequential limit $V$ on $(0,\infty)\times(-\infty,0]$ satisfies $V(y,0)=Ly^{-2/m}/(n-2/m)$, and backward uniqueness in exterior domains \cite{ESS2003} ensures that $V$ is unique.
Thus scaling invariance implies that $V$ is backward self-similar, namely $V(y,s)=(-s)^{-1/m}\Psi(y/\sqrt{-s})$ for $s<0$.
If $L=L_*$, then $V(\cdot,0)=W_*$, so uniqueness yields $V\equiv W_*$.
Assertion \textup{(iii)} then follows from radial monotonicity and the singularity of $W_*$ at the origin.
Conversely, if the blow-up is type II, then $n>4/m$ by Theorem \ref{t1.7}.
Rescaling along a sequence $t_j\to T$ with $(T-t_j)^{1/m}u(0,t_j)\to\infty$, we obtain from \eqref{eq:1.11} and \eqref{eq:3.4} that $cy^{-2/m}\le\Psi(y)\le Cy^{-2/m}$ for $y>0$.
An energy method for $y^{2/m}\Psi(y)$ then forces $\Psi\equiv W_*$, and hence $L=L_*$.
Finally, in the type I case, we use interior parabolic estimates near the spatial origin to show that the limit in \eqref{eq:1.15} exists and is finite and positive (see Section \ref{S8}).

\begin{remark}
\rm
Theorem \ref{t1.8} provides a chemotaxis counterpart of the results of Matano and Merle \cite[Theorems 3.2 and 4.1]{MM2009} for the supercritical semilinear heat equation $z_t=\Delta z+z^{m+1}$ in $\mathbb R^n$ with $n>2+4/m$.
Let $\varphi^*$ denote the positive radial singular stationary solution of this equation.
They showed that if $z$ has bounded, nonnegative, radially symmetric initial data and blows up at the origin at time $T_z$, then $\lim_{x\to0}z(x,T_z)/\varphi^*(x)=1$ if and only if the blow-up is type II.
In the type I case, this limit is infinite if the local blow-up profile is constant, and finite in $(0,\infty)\setminus\{1\}$ otherwise.
For \eqref{eq:1.1}, by contrast, Theorem \ref{t1.6} gives $\lim_{x\to0}U(x)/U_*(x)=L/L_*\in(0,\infty)$, so the infinite-limit case does not occur, and Theorem \ref{t1.8} shows that the blow-up is type II if and only if $L=L_*$.
\end{remark}

The rescaling argument in Section \ref{S8} also yields the following extension of the macroscopic asymptotics of Chabi and Souplet \cite[Theorem 2.2]{CS2026}.
\begin{theorem}\label{t1.11}
Under the assumptions of Theorem \ref{t1.1}, suppose that the blow-up is type I.
Then there exists a positive, nonconstant, nonincreasing function $\Phi$ on $[0,\infty)$ such that
\[
u(x,t)=(1+o(1))(T-t)^{-\frac1m}\Phi\left(\frac{|x|}{\sqrt{T-t}}\right)
\qquad\text{as }(x,t)\to(0,T),\quad t<T,
\]
where $(T-t)^{-1/m}\Phi(|x|/\sqrt{T-t})$ is the $u$-component of a backward self-similar solution of \eqref{eq:1.1}.
For fixed $n$ and $m$, $\Phi$ satisfies $\lim_{y\to\infty}y^{2/m}\Phi(y)=L$ and is uniquely determined by the constant $L$ in Theorem \ref{t1.6}.
\end{theorem}

In the classical case $m=1$, Chabi and Souplet \cite[Remark 3.1(ii)]{CS2026} asked whether time monotonicity of the averaged mass $w$ is sufficient to ensure type I blow-up for $n\ge10$ and bounded, nonnegative, radially nonincreasing initial data.
Our next result gives an affirmative answer in the whole space for all $n\ge3$ and $m\ge1$.
Moreover, it suffices to assume that $w$ is nondecreasing in time in a neighborhood of $(0,T)$.

\begin{theorem}\label{t1.9}
Let $n\ge3$, $m\ge1$, and let $u_0$ satisfy \eqref{eq:1.3}.
Assume that $T<\infty$ and that the averaged mass $w$ defined by \eqref{eq:3.4} satisfies
\begin{equation}\label{eq:1.16}
w_t(r,t)\ge0,\qquad 0\le r\le R_0,\quad t_0\le t<T,
\end{equation}
for some $R_0>0$ and $t_0\in(0,T)$.
Then the blow-up is type I.
\end{theorem}

The conclusion also holds for positive constant initial data, as follows directly from the explicit solution in Remark \ref{r1.0}.

In the proof of Theorem \ref{t1.9}, we argue by contradiction and assume that the blow-up is type II.
By Theorems \ref{t1.7} and \ref{t1.8}, one has $n>2+4/m$ and $L=L_*$, so the rescaled solution converges to $W_*$ and yields precise asymptotics for the coefficients of the linear parabolic equation \eqref{eq:7.6} satisfied by $w_t$ in the region $a\sqrt{T-t}\le r\le R$.
Using \eqref{eq:1.16} and the strong maximum principle to ensure $w_t>0$ near $(0,T)$, we construct a subsolution of order $r^{-p}$ with $p>2+2/m$ in a time-dependent annulus $a\sqrt{T-t}<r<R$, and integration in time then contradicts the upper bound $W(r)\le C r^{-2/m}$ (see Section \ref{S9}).

By Proposition \ref{p3.6}, condition \eqref{eq:1.16} holds if $u_0$ satisfies
\begin{equation}\label{eq:1.10}
u_0\in C^1(\mathbb R^n),\qquad r^{n-1}u_{0,r}(r)+u_0^m(r)\int_0^r u_0(s)s^{n-1}\,ds\ge0,\qquad r>0.
\end{equation}
Therefore Theorem \ref{t1.9} gives the following corollary.

\begin{corollary}\label{c1.10}
Let $n\ge3$, $m\ge1$, and let $u_0$ satisfy \eqref{eq:1.3} and \eqref{eq:1.10}.
If $T<\infty$, then the blow-up is type I and the two-sided estimate \eqref{eq:1.12} holds.
\end{corollary}

\begin{remark}\label{r1.1}
\rm Take $u_0(x)=A(1+|x|^2)^{-\gamma}$ with $0<\gamma\le1/m$ and $A>0$.
Then $u_0\in C^1(\mathbb R^n)$ satisfies \eqref{eq:1.3}, and radial monotonicity gives $\int_0^r u_0(s)s^{n-1}\,ds\ge r^n u_0(r)/n$.
Using $1-m\gamma\ge0$, we obtain
\[
r^{n-1}u_{0,r}(r)+u_0^m(r)\int_0^r u_0(s)s^{n-1}\,ds
\ge \frac{r^n u_0(r)}{1+r^2}\left(\frac{A^m}{n}(1+r^2)^{1-m\gamma}-2\gamma\right)
\ge \frac{r^n u_0(r)}{1+r^2}\left(\frac{A^m}{n}-2\gamma\right),
\]
so \eqref{eq:1.10} holds whenever $A^m\ge 2\gamma n$.
Moreover, Proposition \ref{p3.4} ensures that $T<\infty$ for sufficiently large $A$.
Hence $u_0$ satisfies all the assumptions of Corollary \ref{c1.10}.
Note that $2\gamma\le2/m<n$ implies $u_0\notin L^1(\mathbb R^n)$.
\end{remark}

The outline of the rest of the paper is as follows.
Section \ref{S2} collects preliminary results on local well-posedness, the averaged mass equation, finite-time blow-up, a comparison principle and time monotonicity.
Theorems \ref{t1.1}, \ref{t1.2}, \ref{t1.6} and \ref{t1.7} are proved in Sections \ref{S3}, \ref{S4}, \ref{S5} and \ref{S6}, respectively.
Section \ref{S8} contains the proofs of Theorems \ref{t1.8} and \ref{t1.11}.
Section \ref{S9} is devoted to the proofs of Theorem \ref{t1.9} and Corollary \ref{c1.10}, and the proof of Proposition \ref{p3.1} appears in Section \ref{S7}.

\section{Preliminary Results}\label{S2}

The following proposition gives local existence for the radial solutions of \eqref{eq:1.1} considered in this paper and uniqueness of $u$.
\begin{proposition}\label{p3.1}
Let $n\geq3$, $m\geq1$, and let $u_0$ satisfy \eqref{eq:1.3}. Then there exist a maximal time $T=T(u_0)\in(0,\infty]$ and radial functions
\[
\begin{cases}
u\in C^{2,1}(\mathbb R^n\times(0,T)),\\
v\in C^{2,0}(\mathbb R^n\times(0,T)),
\end{cases}
\]
with $u$ being uniquely determined by the additional requirements that $u\in L^\infty_{\mathrm{loc}}([0,T);L^\infty(\mathbb R^n))$ and that $u\geq0$, such that \eqref{eq:1.1} is satisfied in the classical sense in $\mathbb R^n\times(0,T)$.
The initial data is taken in the sense $\lim_{t\to0}\|u(\cdot,t)-S(t)u_0\|_{L^\infty(\mathbb R^n)}=0$. Here $(S(t))_{t\geq0}$ denotes the heat semigroup on $\mathbb R^n$. Moreover,
\begin{equation}\label{eq:3.2}
\text{either }T=\infty\quad\text{or}\quad\lim_{t\to T}
\|u(\cdot,t)\|_{L^\infty(\mathbb R^n)}=\infty.
\end{equation}
For every $t\in(0,T)$, the function $u(\cdot,t)$ is positive and radially nonincreasing. In addition, if $u_0\in L^1(\mathbb R^n)$, then \begin{equation}\label{eq:3.3}
\|u(\cdot,t)\|_{L^1(\mathbb R^n)}=\|u_0\|_{L^1(\mathbb R^n)},\qquad 0<t<T.
\end{equation}
\end{proposition}

See the appendix (Section \ref{S7}) for the proof of Proposition \ref{p3.1}. As in \cite{SW2019}, the next proposition derives a transformed scalar equation for the averaged mass of $u$ over balls.

\begin{proposition}\label{p3.2}
For any given solution of \eqref{eq:1.1} provided by Proposition \ref{p3.1}, let
\begin{equation}\label{eq:3.4}
w(r, t):=r^{-n}\int_{0}^{r} s^{n-1} u(s, t)\,ds,\quad r>0,\ 0 \le t <T.
\end{equation}
Then $w$ is a classical solution of
\begin{equation}\label{eq:3.5}
w_t - w_{rr} - \frac{n+1}{r}w_r = w(nw+rw_r)^m,\quad r>0,\ 0 < t <T.
\end{equation}
Moreover, $w$ extends continuously to $[0,\infty)\times[0,T)$, and for each $t\in(0,T)$, $w(\cdot,t)$ can be extended to a $C^2$ function up to $r=0$ and $w$ satisfies the boundary condition
\begin{equation}\label{eq:3.6}
w_r(0,t)=0.
\end{equation}
Furthermore, we have
\begin{equation}\label{eq:3.7}
w_r \le 0,\quad r>0,\ 0 < t <T.
\end{equation}
\end{proposition}
\begin{proof}
Using $\Delta = r^{1-n}\partial_r\left(r^{n-1}\partial_r\right)$, multiplying the second equation in \eqref{eq:1.1} by $r^{n-1}$, integrating over $(0,r)$ and using $v_r(0,t)=0$, we get
\begin{equation}\label{eq:3.8}
v_r = -r^{1-n}\int_{0}^{r} s^{n-1}u\,ds = -rw.
\end{equation}
On the other hand, from the first equation in \eqref{eq:1.1}, one has $r^{n-1}u_t=\left(r^{n-1}(u_r-u^mv_r)\right)_r$.
Integrating over $(0,r)$ and using $u_r(0,t)=v_r(0,t)=0$, we obtain
\begin{equation}\label{eq:3.9}
w_t=  \frac{u_r}{r}  -\frac{u^mv_r}{r}.
\end{equation}
Differentiating \eqref{eq:3.4}, we obtain $w_r=-nw/r+u/r$, hence
\begin{equation}\label{eq:3.10}
u = rw_r + nw
\end{equation}
and
\begin{equation}\label{eq:3.11}
u_r = rw_{rr} + (n+1)w_r.
\end{equation}
Substituting \eqref{eq:3.8}, \eqref{eq:3.10} and \eqref{eq:3.11} into \eqref{eq:3.9}, we obtain \eqref{eq:3.5}. By Proposition \ref{p3.1}, $\lim_{t\to0}\|u(\cdot,t)-S(t)u_0\|_{L^\infty(\mathbb R^n)}=0$. Together with the existence of $\lim_{r\to0^+}u_0(r)$ from \eqref{eq:1.3}, this implies $w\in C([0,\infty)\times[0,T))$ with $w(0,0)=\lim_{r\to0^+}u_0(r)/n$. Next, from \eqref{eq:3.4}, we easily see that, for each $t\in(0,T)$, $w(\cdot,t)$ can be extended to a $C^2$ function up to $r=0$. The boundary condition \eqref{eq:3.6} at $r=0$ then follows from the radial symmetry of $u$ and \eqref{eq:3.11}. Finally let us prove \eqref{eq:3.7}. Since $u_r\le0$ in $[0,\infty)\times(0,T)$ by Proposition \ref{p3.1}, we have
\begin{equation}\label{eq:3.12}
nw(r,t)\ge r^{-n}u(r,t)\int_{0}^{r}ns^{n-1}\,ds = u(r,t).
\end{equation}
Property \eqref{eq:3.7} then follows from \eqref{eq:3.10}.
\end{proof}

\begin{remark}\label{r3.3}
\rm
For future reference we observe that, as a consequence of Proposition \ref{p3.2}, $w$ can be viewed as a solution of
\begin{equation}\label{eq:3.13}
w_t-\tilde{\Delta}w
=w\left(nw+x\cdot\tilde{\nabla}w\right)^m
=wu^m
\quad \text{in } \mathbb{R}^{n+2}\times(0,T),
\end{equation}
where $\tilde{\Delta}$, $\tilde{\nabla}$ are respectively the Laplacian and the spatial gradient in $n+2$ space variables.
By Proposition \ref{p3.1}, $u>0$ for $0<t<T$, and hence $w>0$ by \eqref{eq:3.4}.
Standard parabolic regularity for \eqref{eq:1.1} then yields $u\in C^\infty(\mathbb R^n\times(0,T))$. Since $u$ is radial, $u(r,t)$ and $w(r,t)=\int_0^1 s^{n-1}u(sr,t)\,ds$ extend to smooth even functions of $r\in\mathbb R$, whence their radial extensions, still denoted by $u$ and $w$, belong to $C^\infty(\mathbb R^{n+2}\times(0,T))$.
\end{remark}

The following finite-time blow-up criterion extends \cite[Proposition 3.4(ii)]{SW2019} to $m\ge1$.

\begin{proposition}\label{p3.4}
Let $n\ge3$, $m\ge1$, and let $u_0$ satisfy \eqref{eq:1.3}. There exists $c(n,m)>0$ such that if
\[
\int_{\mathbb{R}^n} u_0(x) e^{-|x|^2}\,dx > c(n,m),
\]
then the solution of \eqref{eq:1.1} blows up in finite time $T<\infty$.
\end{proposition}
\begin{proof}
Let $w$ be the corresponding solution of \eqref{eq:3.5}--\eqref{eq:3.6} given by Proposition \ref{p3.2}. By Remark \ref{r3.3}, $w$ satisfies
$w_t-\tilde{\Delta} w=wu^m$ in $\mathbb{R}^{n+2} \times(0, T)$.
Let $\phi(x)=e^{-|x|^2}$, $x \in \mathbb{R}^{n+2}$, and define $y(t)=\int_{\mathbb{R}^{n+2}} w\phi\,dx>0$. A straightforward calculation yields $\tilde{\Delta}\phi\ge -2(n+2)\phi$. Using the fast decay of $\phi$ and \eqref{eq:3.12}, integration by parts over $\mathbb{R}^{n+2}$ yields
\begin{equation}\label{eq:3.14}
\begin{aligned}
y'(t)&=\int_{\mathbb{R}^{n+2}} \tilde{\Delta}w \phi\,dx+\int_{\mathbb{R}^{n+2}} u^mw\phi\,dx\\& =\int_{\mathbb{R}^{n+2}} w\tilde{\Delta}\phi \,dx+\int_{\mathbb{R}^{n+2}} u^mw\phi\,dx\\ &\geq -2(n+2)y+\frac{1}{n}\int_{\mathbb{R}^{n+2}} u^{m+1}\phi\,dx,\qquad 0<t<T.
\end{aligned}
\end{equation}
We next estimate the last integral from below. Using \eqref{eq:3.4}, one obtains
\begin{equation}\label{eq:3.15}
\begin{aligned}
y(t)&=|\mathbb{S}^{n+1}|\int_0^\infty w(r,t)e^{-r^2}r^{n+1}\,dr \\
&=|\mathbb{S}^{n+1}|\int_0^\infty re^{-r^2}\left(\int_0^r u(s,t)s^{n-1}\,ds\right)dr \\
&=|\mathbb{S}^{n+1}|\int_0^\infty u(s,t)s^{n-1} \left(\int_s^\infty re^{-r^2}\,dr
\right)ds \\
&=\frac{|\mathbb{S}^{n+1}|}{2}\int_0^\infty u(s,t)s^{n-1}e^{-s^2}\,ds,
\end{aligned}
\end{equation}
where $\mathbb{S}^{n+1}$ denotes the unit sphere in $\mathbb{R}^{n+2}$. By \eqref{eq:3.15} and H\"older's inequality, we derive
\begin{equation}\label{eq:3.17}
\begin{aligned}
\frac{2}{|\mathbb{S}^{n+1}|}y(t)
&=\int_0^\infty u(r,t)e^{-r^2}r^{n-1}\,dr \\
&=\int_0^\infty
\left(u e^{-\frac{r^2}{m+1}}r^{\frac{n+1}{m+1}}\right)
\left(e^{-\frac{mr^2}{m+1}} r^{\,n-1-\frac{n+1}{m+1}}\right) \, dr \\&\le
\left(\int_0^\infty u^{m+1}e^{-r^2}r^{n+1}\,dr\right)^{\frac1{m+1}}
\left(\int_0^\infty e^{-r^2}r^{\,n-1-\frac{2}{m}}\,dr\right)^{\frac{m}{m+1}}.
\end{aligned}
\end{equation}
Let
\[
D(n,m):=\int_0^\infty e^{-r^2} r^{n-1-\frac{2}{m}}\,dr
=\frac12\int_0^\infty e^{-s} s^{\frac{n}{2}-\frac{1}{m}-1}\,ds
=\frac12\Gamma\left(\frac{n}{2}-\frac{1}{m}\right).
\]
Therefore $D(n,m)<\infty$ precisely when $n/2 - 1/m>0$, that is, $m> 2/n$. From \eqref{eq:3.17}, we find
\begin{equation}\label{eq:3.19}
\begin{aligned}
\frac1n \int_{\mathbb{R}^{n+2}}u^{m+1}\phi\,dx
&=\frac{|\mathbb{S}^{n+1}|}{n}\int_0^\infty u^{m+1}e^{-r^2}r^{n+1}\,dr \\
&\ge\frac{|\mathbb{S}^{n+1}|}{n}D^{-m}(n,m)\left(\frac{2}{|\mathbb{S}^{n+1}|}y(t)\right)^{m+1}=C_1(n,m)y^{m+1}(t),
\end{aligned}
\end{equation}
where $C_1(n,m)=2^{m+1}\big/\left(n|\mathbb{S}^{n+1}|^{m}D^m(n,m)\right)$.
Inserting \eqref{eq:3.19} into \eqref{eq:3.14}, we obtain
\begin{equation}\label{eq:3.20}
y'(t)
\ge
-2(n+2)y(t)
+
C_1(n,m)y^{m+1}(t),
\qquad 0<t<T.
\end{equation}
Suppose that
\begin{equation}\label{eq:3.21}
y(0)>\left(\frac{2(n+2)}{C_1(n,m)}\right)^{\frac1m}.
\end{equation}
Then, by a standard comparison argument, \eqref{eq:3.20} implies that $y(t)\ge y(0)$, which gives
\[
y'(t)\ge\left(C_1(n,m)-\frac{2(n+2)}{y^m(0)}\right)y^{m+1}(t), \qquad0<t<T.
\]
The coefficient on the right-hand side is positive by \eqref{eq:3.21}. Since $m\ge1$, no positive solution of this differential inequality can exist globally. Therefore, $T<\infty$. By virtue of \eqref{eq:3.15}, one obtains
\[ y(0) = \frac{|\mathbb{S}^{n+1}|}{2} \int_0^\infty u_0(r)e^{-r^2}r^{n-1}\,dr. \]
Since $ \int_{\mathbb{R}^n} u_0(x)e^{-|x|^2}\,dx = |\mathbb{S}^{n-1}| \int_0^\infty u_0(r)e^{-r^2}r^{n-1}\,dr,$ we have
\[ y(0) = \frac{|\mathbb{S}^{n+1}|} {2|\mathbb{S}^{n-1}|} \int_{\mathbb{R}^n} u_0(x)e^{-|x|^2}\,dx. \]
Thus \eqref{eq:3.21} is guaranteed whenever
\[
\int_{\mathbb{R}^n} u_0(x)e^{-|x|^2}\,dx > \frac{2|\mathbb{S}^{n-1}|}{|\mathbb{S}^{n+1}|} \left(\frac{2(n+2)}{C_1(n,m)}\right)^{\frac1m},
\]
from which Proposition \ref{p3.4} follows.
\end{proof}

The next lemma adapts the proof of \cite[Proposition 52.6]{QS2007} to obtain a comparison principle for \eqref{eq:3.5} used in Proposition \ref{p3.6} and Section \ref{S7}.

\begin{lemma}\label{l3.5}
Let $n\ge3$, $m\ge1$, and $T_0>0$. Suppose that
\[
w_i\in C\big([0,\infty)\times[0,T_0]\big)
\cap C^{2,1}\big((0,\infty)\times(0,T_0)\big),
\qquad i=1,2.
\]
For $r>0$ and $0<t<T_0$, set
\[
q_i(r,t):=nw_i(r,t)+r(w_i)_r(r,t),
\qquad i=1,2.
\]
Assume that there exists $K>0$ such that
\begin{equation}\label{eq:3.22}
0\le q_i(r,t)\le K,
\qquad r>0,\quad 0<t<T_0,\quad i=1,2,
\end{equation}
and that
\begin{equation}\label{eq:3.23}
(w_1)_t-(w_1)_{rr}
-\frac{n+1}{r}(w_1)_r-w_1q_1^m
\le0
\end{equation}
and
\begin{equation}\label{eq:3.24}
(w_2)_t-(w_2)_{rr}
-\frac{n+1}{r}(w_2)_r-w_2q_2^m
\ge0
\end{equation}
in $(0,\infty)\times(0,T_0)$. If
\begin{equation}\label{eq:3.25}
w_1(r,0)\le w_2(r,0),
\qquad r\ge0,
\end{equation}
then
\begin{equation}\label{eq:3.26}
w_1(r,t)\le w_2(r,t),
\qquad r\ge0,\quad 0\le t\le T_0.
\end{equation}
\end{lemma}

\begin{proof}
First, by the definition of $q_i$, $\left(r^nw_i(r,t)\right)_r=r^{n-1}q_i(r,t).$ For fixed $t\in(0,T_0)$, integrating over $(\rho,r)$ with $0<\rho<r$ and then letting $\rho\to 0$, we obtain
\begin{equation}\label{eq:3.27}
w_i(r,t)=r^{-n}\int_0^r s^{n-1}q_i(s,t)\,ds,\qquad 0\le w_i(r,t)\le\frac Kn.
\end{equation}
Indeed, the continuity of $w_i$ at $r=0$ implies
\[
\rho^nw_i(\rho,t)\to 0
\qquad\text{as }\rho \to 0.
\]
By continuity, the bounds in \eqref{eq:3.27} also hold at $r=0$ and at $t=0,T_0$. Fix $T_1\in(0,T_0)$ and define
\[
\Psi(r):=1+r^2+r^{-n}, \qquad r>0.
\]
Direct differentiation gives $\Psi_r=2r-nr^{-n-1}$ and $\Psi_{rr}=2+n(n+1)r^{-n-2}$, which yields
\begin{equation}\label{eq:3.29}
\Psi_{rr}+\frac{n+1}{r}\Psi_r=2(n+2)
\end{equation}
and
\begin{equation}\label{eq:3.30}
0<n\Psi+r\Psi_r=n+(n+2)r^2\le(n+2)\Psi.
\end{equation}
Set $C_0:=K^m\big(1+m(n+2)/n\big)$ and $L:=C_0+2(n+2)+1$. For arbitrary $\varepsilon>0$, define
\begin{equation}\label{eq:3.31}
Z(r,t):=w_1(r,t)-w_2(r,t)-\varepsilon e^{Lt}\Psi(r),
\qquad r>0,\quad 0\le t\le T_1.
\end{equation}
By \eqref{eq:3.25}, $Z(r,0)\le -\varepsilon\Psi(r)<0$ for all $r>0$. Moreover, $w_1$ and $w_2$ are uniformly bounded by \eqref{eq:3.27} and $e^{Lt}\ge1$, so
\[
Z(r,t)\to -\infty \quad\text{as }r \to 0 \quad\text{or}\quad r\to\infty,
\]
uniformly for $t\in[0,T_1]$. Suppose, for contradiction, that $Z$ takes a nonnegative value in $(0,\infty)\times[0,T_1]$. By the preceding uniform limits, there exist $0<r_1<r_2<\infty$ such that $Z(r,t)<0$ for all $t\in[0,T_1]$ whenever $0<r\le r_1$ or $r\ge r_2$. Since $Z$ is continuous on $[r_1,r_2]\times[0,T_1]$ and $Z(\cdot,0)<0$, there exist a first time $t_*\in(0,T_1]$ and a point $r_*\in(r_1,r_2)$ such that $Z(r_*,t_*)=0$ and $Z(r,t)\le0$ on $(0,\infty)\times[0,t_*]$. Consequently,
\begin{equation}\label{eq:3.33}
Z=0,\qquad Z_r=0,\qquad Z_{rr}\le0,\qquad Z_t\ge0 \qquad\text{at } (r_*,t_*).
\end{equation}
In the following estimates, all functions and derivatives are evaluated at $(r_*,t_*)$. From \eqref{eq:3.31} and \eqref{eq:3.33}, it follows that
\begin{equation}\label{eq:3.34}
w_1-w_2=\varepsilon e^{Lt_*}\Psi, \qquad (w_1)_r-(w_2)_r=\varepsilon e^{Lt_*}\Psi_r,
\end{equation}
and hence, by \eqref{eq:3.30},
\begin{equation}\label{eq:3.35}
q_1-q_2=n(w_1-w_2)+r\left((w_1)_r-(w_2)_r\right)=\varepsilon e^{Lt_*}(n\Psi+r\Psi_r)>0.
\end{equation}
For $0\le\beta\le\alpha\le K$, the assumption $m\ge1$ gives $\alpha^m-\beta^m=\int_\beta^\alpha ms^{m-1}\,ds\le mK^{m-1}(\alpha-\beta)$, which, in conjunction with \eqref{eq:3.22} and \eqref{eq:3.35}, shows that $q_1^m-q_2^m \le mK^{m-1}(q_1-q_2)$. Combining this with \eqref{eq:3.27}, \eqref{eq:3.30}, \eqref{eq:3.34} and \eqref{eq:3.35}, we obtain
\begin{equation}\label{eq:3.36}
\begin{aligned}
w_1q_1^m-w_2q_2^m
&=(w_1-w_2)q_1^m+w_2(q_1^m-q_2^m)\\
&\le \varepsilon e^{Lt_*}\Psi K^m +\frac Kn\,mK^{m-1}\varepsilon e^{Lt_*}(n\Psi+r\Psi_r)\\
&\le C_0\varepsilon e^{Lt_*}\Psi.
\end{aligned}
\end{equation}
Subtracting \eqref{eq:3.24} from \eqref{eq:3.23} and using \eqref{eq:3.29}, \eqref{eq:3.31}, \eqref{eq:3.36}, $\Psi\ge1$ and $L=C_0+2(n+2)+1$, we deduce that at $(r_*,t_*)$,
\begin{equation}\label{eq:3.38}
\begin{aligned}
Z_t-Z_{rr}-\frac{n+1}{r}Z_r
&\le w_1q_1^m-w_2q_2^m-L\varepsilon e^{Lt_*}\Psi+\varepsilon e^{Lt_*}\left(\Psi_{rr}+\frac{n+1}{r}\Psi_r\right)\\
&\le \varepsilon e^{Lt_*}\left((C_0-L)\Psi+2(n+2)\right)\\
&\le -\varepsilon e^{Lt_*}\Psi<0.
\end{aligned}
\end{equation}
On the other hand, \eqref{eq:3.33} implies
\[
Z_t-Z_{rr}-\frac{n+1}{r}Z_r\ge0 \qquad\text{at } (r_*,t_*),
\]
which contradicts \eqref{eq:3.38}. Therefore, for every $\varepsilon>0$,
\[
w_1(r,t)-w_2(r,t)<\varepsilon e^{Lt}\Psi(r),\qquad r>0,\quad 0\le t\le T_1.
\]
Since $L$ is independent of $\varepsilon$ and $\Psi(r)<\infty$, letting $\varepsilon\to 0$ yields
\[
w_1(r,t)\le w_2(r,t),\qquad r>0,\quad 0\le t\le T_1.
\]
By continuity at $r=0$, the same inequality holds there. Since $T_1\in(0,T_0)$ is arbitrary and $w_1,w_2$ are continuous on $[0,\infty)\times[0,T_0]$, we obtain \eqref{eq:3.26}.
\end{proof}

Next, we show that $w$ is nondecreasing in time under \eqref{eq:1.10}.
\begin{proposition}\label{p3.6}
Let $n\ge3$, $m\ge1$, and let $u_0$ satisfy
\eqref{eq:1.3} and \eqref{eq:1.10}.
Then the solution $w$ of \eqref{eq:3.5}--\eqref{eq:3.6} satisfies
\begin{equation}\label{eq:3.40}
w_t(r,t)\ge0,\qquad r\ge0,\quad 0<t<T.
\end{equation}
\end{proposition}

\begin{proof}
Let $w_0(r):=w(r,0)$. Since $u_0\in C^1(\mathbb R^n)$ by \eqref{eq:1.10}, differentiating \eqref{eq:3.4} gives $w_{0,r}=(u_0-nw_0)/r$ for $r>0$ and hence $w_0\in C^2((0,\infty))$. Using $u_0=nw_0+rw_{0,r}$ and $u_{0,r}=rw_{0,rr}+(n+1)w_{0,r}$, we obtain, for all $r>0$,
\begin{equation*}
\begin{aligned}
w_{0,rr}+\frac{n+1}{r}w_{0,r}+w_0(nw_0+rw_{0,r})^m&=\frac{u_{0,r}}{r}+u_0^m(r) r^{-n}\int_0^r s^{n-1}u_0(s)\,ds\\
&=r^{-n}\left(r^{n-1}u_{0,r}(r)+u_0^m(r)\int_0^r s^{n-1}u_0(s)\,ds\right)
\ge0
\end{aligned}
\end{equation*}
by \eqref{eq:1.10}. Hence the time independent function $\underline w(r,t):=w_0(r)$ is a subsolution of \eqref{eq:3.5}. Fix $T_0\in(0,T)$. The boundedness and regularity
assumptions required in Lemma \ref{l3.5} follow from Propositions \ref{p3.1} and \ref{p3.2}, together with $u_0\in C^1(\mathbb{R}^n)$ from \eqref{eq:1.10}. Indeed, the quantities associated with $\underline w$ and $w$ are respectively $q_1=nw_0+rw_{0,r}=u_0$ and $q_2=nw+rw_r=u$ and hence are nonnegative and bounded on
$[0,\infty)\times[0,T_0]$. Since $\underline w(r,0)=w(r,0)=w_0(r)$, Lemma \ref{l3.5} yields
\[
w(r,t)\ge w_0(r),\qquad r\ge0,\quad 0\le t\le T_0.
\]
Since $T_0<T$ is arbitrary, we obtain
\begin{equation}\label{eq:3.42}
w(r,t)\ge w_0(r),\qquad r\ge0,\quad 0\le t<T.
\end{equation}
Now fix $\tau\in(0,T)$ and define $w^\tau(r,t):=w(r,t+\tau)$ for all $0\le t<T-\tau$.
Since \eqref{eq:3.5} is autonomous, $w^\tau$ satisfies the same equation as $w$. Moreover, by \eqref{eq:3.42},
\begin{equation}\label{eq:3.43}
w^\tau(r,0)=w(r,\tau)\ge w_0(r)=w(r,0).
\end{equation}
Fix $T_0\in(0,T-\tau)$. The quantities associated with $w(r,t)$ and $w^\tau(r,t)$ are respectively $q_1(r,t)=u(r,t)$ and $q_2(r,t)=u(r,t+\tau)$, which are nonnegative and bounded on $[0,\infty)\times[0,T_0]$. Therefore, by \eqref{eq:3.43} and a second application of Lemma \ref{l3.5},
\[
w(r,t+\tau)\ge w(r,t),\qquad r\ge0,\quad 0\le t\le T_0.
\]
Since $T_0<T-\tau$ is arbitrary, it follows that
\begin{equation}\label{eq:3.44}
w(r,t+\tau)\ge w(r,t), \qquad r\ge0,\quad 0\le t<T-\tau.
\end{equation}
Finally, for fixed $r\ge0$ and $t\in(0,T)$, we have from
\eqref{eq:3.44}
\[
\frac{w(r,t+\tau)-w(r,t)}{\tau}\ge0,\qquad0<\tau<T-t.
\]
Letting $\tau \to 0$ yields
\[
w_t(r,t)\ge0, \qquad r\ge0,\quad 0<t<T,
\]
which proves \eqref{eq:3.40}.
\end{proof}

\section{Upper Estimates: Proof of Theorem \ref{t1.1}}\label{S3}

The following lemma shows that the blow-up set cannot be $\mathbb R^n$ when $u_0$ is not constant.

\begin{lemma}\label{l3.01}
Let $n\ge3$, $m\ge1$, and let $u_0$ satisfy \eqref{eq:1.3}.
If $T<\infty$, then $B(u_0)\ne\mathbb R^n$.
\end{lemma}

\begin{proof}
Suppose by contradiction that $B(u_0)=\mathbb R^n$.
For any fixed $r>0$, every point with $|x|=2r$ is a blow-up point.
Hence there is a sequence $(x_j,t_j)$ with $|x_j|\to2r$ and $t_j\to T$ such that $u(|x_j|,t_j)+|v_r(|x_j|,t_j)|\to\infty$.
By \eqref{eq:3.8} and \eqref{eq:3.12}, we have $u(\rho,t)+|v_r(\rho,t)|\le(n+\rho)w(\rho,t)$ for all $\rho>0$ and $0<t<T$.
Using \eqref{eq:3.7} and $r<|x_j|<3r$ for large $j$, we get $w(r,t_j)\to\infty$ as $j\to\infty$.
On the other hand, from Proposition \ref{p3.1}, \eqref{eq:3.8}, \eqref{eq:3.9} and \eqref{eq:3.12}, we have $w_t=u_r/r+wu^m\le n^m w^{m+1}$, and hence $\partial_t\left(w^{-m}\right)\ge-mn^m$.
For any $t\in(0,T)$, integrating this inequality from $t$ to $t_j$ and letting $j\to\infty$, we obtain
\begin{equation}\label{eq:3.01}
nw(r,t)\ge\left(m(T-t)\right)^{-\frac1m},\qquad r\ge0,\quad 0<t<T,
\end{equation}
where the case $r=0$ follows by continuity.
By Remark \ref{r3.3}, we can treat $w$ as a radial function in $\mathbb R^{n+2}\times(0,T)$.
Set
\[
y=\frac{x}{\sqrt{T-t}},\qquad s=-\log(T-t),\qquad
G(y,s)=n\left(m(T-t)\right)^{\frac1m}w(x,t)-1.
\]
Then $G\ge0$ by \eqref{eq:3.01}, and \eqref{eq:3.10} gives $1+G+(y\cdot\tilde\nabla G)/n=(m(T-t))^{1/m}u(x,t)\ge0$, where $\tilde\nabla$ and $\tilde\Delta$ are taken in $y\in\mathbb R^{n+2}$.
Rewriting \eqref{eq:3.13} in $(y,s)$ and using $z^m-1\ge m(z-1)$ for all $z\ge0$ and $m\ge1$, we get
\begin{equation}\label{eq:3.02}
\begin{aligned}
G_s&=\tilde\Delta G-\frac12 y\cdot\tilde\nabla G
+\frac{1+G}{m}\left(\left(1+G+\frac{y\cdot\tilde\nabla G}{n}\right)^m-1\right)\\
&\ge\tilde\Delta G-\frac{n-2}{2n}y\cdot\tilde\nabla G+G+G^2+\frac1n G\,y\cdot\tilde\nabla G.
\end{aligned}
\end{equation}
Consider the Gaussian probability measure
\[
d\mu=\left(\frac{n-2}{4\pi n}\right)^{\frac{n+2}{2}}
e^{-\frac{n-2}{4n}|y|^2}\,dy,\qquad y\in\mathbb R^{n+2}.
\]
We claim that
\begin{equation}\label{eq:3.03}
\int_{\mathbb R^{n+2}} G(y,s_2)\,d\mu-\int_{\mathbb R^{n+2}} G(y,s_1)\,d\mu
\ge\frac{n-2}{2n}\int_{s_1}^{s_2}\left(\int_{\mathbb R^{n+2}} G(y,s)\,d\mu\right)^2ds
\end{equation}
for all $-\log T<s_1<s_2<\infty$.
To prove \eqref{eq:3.03}, fix $R>0$, set $B_R:=\{y\in\mathbb R^{n+2}:|y|<R\}$, and integrate the inequality in \eqref{eq:3.02} over $B_R\times(s_1,s_2)$ with respect to $d\mu\,ds$.
Let $\nu$ be the unit outward normal on $\partial B_R$, so $\nu=y/R$ and $y\cdot\nu=R>0$.
Integrating by parts in $y$ on $B_R$ and using $2G\,y\cdot\tilde\nabla G=y\cdot\tilde\nabla(G^2)$, we obtain
\begin{equation}\label{eq:3.04}
\begin{aligned}
&\int_{B_R} G(y,s_2)\,d\mu-\int_{B_R} G(y,s_1)\,d\mu\\
&\ge\int_{s_1}^{s_2}\!\int_{B_R}\left(G+\frac{n-2}{2n}\left(1+\frac{|y|^2}{2n}\right)
G^2\right)d\mu\,ds+\left(\frac{n-2}{4\pi n}\right)^{\frac{n+2}{2}}e^{-\frac{n-2}{4n}R^2}\int_{s_1}^{s_2}\!\int_{\partial B_R}\partial_\nu G\,dS\,ds.
\end{aligned}
\end{equation}
By Proposition \ref{p3.1}, \eqref{eq:3.4}, \eqref{eq:3.10}, \eqref{eq:3.12} and \eqref{eq:3.01}, both $G$ and $y\cdot\tilde\nabla G$ are bounded on $\mathbb R^{n+2}\times[s_1,s_2]$, so $|\partial_\nu G|=|y\cdot\tilde\nabla G|/R\le C_1/R$ on $\partial B_R\times[s_1,s_2]$ for some $C_1>0$ independent of $R$.
Hence the boundary term in \eqref{eq:3.04} satisfies
\[
\left(\frac{n-2}{4\pi n}\right)^{\frac{n+2}{2}}e^{-\frac{n-2}{4n}R^2}\left|\int_{s_1}^{s_2}\!\int_{\partial B_R}\partial_\nu G\,dS\,ds\right|
\le C_2(s_2-s_1)R^n e^{-\frac{n-2}{4n}R^2}\to0\qquad\text{as }R\to\infty,
\]
with $C_2>0$ independent of $R$.
Letting $R\to\infty$ in \eqref{eq:3.04} by the dominated convergence theorem, we get
\[
\int_{\mathbb R^{n+2}} G(y,s_2)\,d\mu-\int_{\mathbb R^{n+2}} G(y,s_1)\,d\mu
\ge\int_{s_1}^{s_2}\!\int_{\mathbb R^{n+2}}\left(G+\frac{n-2}{2n}
\left(1+\frac{|y|^2}{2n}\right)G^2\right)d\mu\,ds.
\]
Using $G\ge0$, $1+|y|^2/(2n)\ge1$ and $\mu(\mathbb R^{n+2})=1$, we apply Jensen's inequality to get \eqref{eq:3.03}.
Let $I(s):=\int_{\mathbb R^{n+2}} G(y,s)\,d\mu$ for $s>-\log T$.
Applying the dominated convergence theorem and \eqref{eq:3.03}, we see that $I$ is continuous and nondecreasing on $(-\log T,\infty)$, and satisfies $I'(s)\ge(n-2)I^2(s)/(2n)$ for a.e. $s>-\log T$.
If $I\equiv0$ on $(-\log T,\infty)$, then $G\ge0$ and continuity give $G\equiv0$, so $nw(r,t)=(m(T-t))^{-1/m}$ for all $r>0$ and $0<t<T$.
Letting $t\to0$ by Proposition \ref{p3.2} and using \eqref{eq:3.4}, we get $nw(r,0)=(mT)^{-1/m}$ for all $r>0$, so $u_0=(mT)^{-1/m}$ a.e., which contradicts \eqref{eq:1.3}.
Hence $I(s_0)>0$ for some $s_0>-\log T$.
Since $-1/I$ is nondecreasing on $[s_0,\infty)$ with derivative $I'/I^2$ a.e., we have
\[
\frac{1}{I(s)}
\le\frac{1}{I(s_0)}-\int_{s_0}^s\frac{I'(\sigma)}{I^2(\sigma)}\,d\sigma
\le\frac{1}{I(s_0)}-\frac{n-2}{2n}(s-s_0),\qquad s>s_0,
\]
which contradicts $I(s)>0$ for $s$ large enough.
\end{proof}

The proof of Theorem \ref{t1.1} is based on modifications of the argument in \cite{SW2019}, using a nonlocal parabolic inequality and the maximum principle to show that $J=w_r+\varepsilon r w^{m+1}\le0$ for sufficiently small $\varepsilon>0$. In the following proof, we set $T_0:=T/2$.

\begin{proof}[Proof of Theorem \ref{t1.1}]
\noindent\textbf{Step 1. Single-point blow-up.}
From Proposition \ref{p3.1}, we have  $u(0,t)=\|u(\cdot,t)\|_{L^\infty(\mathbb R^n)}\to\infty$ as $t\to T$, and hence $0\in B(u_0)$. Since $B(u_0)\ne\mathbb R^n$ by Lemma \ref{l3.01}, there exists $a>0$ such that $u(a,t)+|v_r(a,t)|$ is bounded on $[T_0,T)$. By \eqref{eq:3.8}, there exists $C_1>0$ such that $w(a,t)\le C_1$ for all $T_0\le t<T$. Using \eqref{eq:3.4} and \eqref{eq:3.7}, we have $w(r,t)\le(a/r)^n w(a,t)$ for $0<r\le a$ and $w(r,t)\le w(a,t)$ for $r\ge a$, which gives
\begin{equation}\label{eq:4.1}
w(r,t)\le C_1\max\left\{1,\left(\frac{a}{r}\right)^n\right\},\qquad r>0,\quad T_0\le t<T.
\end{equation}
Combining \eqref{eq:3.8}, \eqref{eq:3.12} and \eqref{eq:4.1}, we obtain
\begin{equation}\label{eq:4.2}
u(r,t)+|v_r(r,t)|\le(n+r)w(r,t)\le C_1(n+r)\max\left\{1,\left(\frac{a}{r}\right)^n\right\},\qquad r>0,\quad T_0\le t<T.
\end{equation}
Since $|\nabla v(x,t)|=|v_r(|x|,t)|$ for $x\ne0$, it follows from \eqref{eq:4.2} that $B(u_0)=\{0\}$.

\noindent\textbf{Step 2. Uniform negativity of $w_r$ on the parabolic boundary.}
By Remark \ref{r3.3}, $w$ satisfies \eqref{eq:3.13}.
Setting $V:=\partial_{x_1}w$, we have $V\le0$ in $\mathbb R^{n+2}_+:=\{x\in\mathbb R^{n+2}:x_1>0\},$ due to $w_r\le0$ by Proposition \ref{p3.2}. Differentiating \eqref{eq:3.13} with respect to $x_1$, and observing that
\[
\partial_{x_1}\bigl(nw+x\cdot\tilde{\nabla} w\bigr)
=nV+\partial_{x_1}\bigl(x\cdot\tilde{\nabla} w\bigr)
=(n+1)V+x\cdot\tilde{\nabla} V,
\]
we obtain
\begin{equation}\label{eq:4.4}
\begin{aligned}
V_t-\tilde{\Delta} V
={}&mw\bigl(nw+x\cdot\tilde{\nabla} w\bigr)^{m-1}x\cdot\tilde{\nabla} V\\
&+\left(\left(nw+x\cdot\tilde{\nabla} w\right)^m
+m(n+1)w\left(nw+x\cdot\tilde{\nabla} w\right)^{m-1}\right)V.
\end{aligned}
\end{equation}
Since $u_0$ is nonconstant, $V\not\equiv0$. It then follows from the strong maximum principle and the Hopf lemma applied to \eqref{eq:4.4} that
\[
w_r(r,T_0)=V(r,0,\ldots,0,T_0)<0,\qquad 0<r\le1,
\]
and
\[
w_{rr}(0,T_0)=V_{x_1}(0,T_0)<0.
\]
Hence, there exists $C_2>0$ such that
\begin{equation}\label{eq:4.5}
w_r(r,T_0)\le-C_2r,\qquad0\le r\le1.
\end{equation}
On the other hand, since $B(u_0)=\{0\}$ by Step 1, it follows from \eqref{eq:3.8} and \eqref{eq:3.10} that $u$, $w$ and $w_r$ remain bounded on $[T_0,T)$ in a neighborhood of $r=1$. In view of $m\ge1$, interior parabolic regularity implies that $V$ extends as a $C^{2,1}$ solution of \eqref{eq:4.4} up to $t=T$ near $\{|x|=1\}$, and the strong maximum principle then yields $C_3>0$ such that
\begin{equation}\label{eq:4.6}
w_r(1,t)\le-C_3,\qquad T_0\le t<T.
\end{equation}

\noindent\textbf{Step 3. Local parabolic identity for $J$.}
Differentiating \eqref{eq:3.5} with respect to $r$, we obtain
\[
(\partial_t-\partial_r^2)w_r=\frac{n+1}{r}w_{rr}-\frac{n+1}{r^2}w_r+(wu^m)_r.
\]
Using $u_r=(n+1)w_r+rw_{rr}$, we have $(wu^m)_r=\left(u^m+m(n+1)wu^{m-1}\right)w_r+mrwu^{m-1}w_{rr}$,
which gives
\begin{equation}\label{eq:4.7}
\begin{aligned}
(w_r)_t={}&(w_r)_{rr}+\left(\frac{n+1}{r}+mrwu^{m-1}\right)(w_r)_r
+\left(u^m+m(n+1)wu^{m-1}-\frac{n+1}{r^2}\right)w_r.
\end{aligned}
\end{equation}
For $\varepsilon>0$ to be chosen in Step 4, let $F(w):=w^{m+1}$ and define
\begin{equation}\label{eq:4.8}
J:=w_r+\varepsilon rF(w)
=w_r+\varepsilon r w^{m+1},
\qquad 0\le r\le1,\quad 0<t<T
\end{equation}
with $J(0,t)=0$. For $0<r<1$, define
\[
\begin{aligned}
P\phi:=\phi_t-\phi_{rr}-\left(\frac{n+1}{r}+mrwu^{m-1}\right)\phi_r+\left(\frac{n+1}{r^2}-u^m-m(n+1)wu^{m-1}\right)\phi.
\end{aligned}
\]
Then \eqref{eq:4.7} yields $P(w_r)=0$, which leads to $PJ=\varepsilon P(rF(w))$. By the product and chain rules,
\[
\begin{aligned}
P(rF(w))&=rF'(w)(w_t-w_{rr})-rF''(w)w_r^2-2F'(w)w_r
\\& \quad-\left(\frac{n+1}{r}+mrwu^{m-1}\right)\bigl(F(w)+rF'(w)w_r\bigr)
\\& \quad +\left(\frac{n+1}{r^2}-u^m-m(n+1)wu^{m-1}\right)rF(w).
\end{aligned}
\]
Inserting $w_t-w_{rr}=(n+1)w_r/r+wu^m$, one obtains
\[
\begin{aligned}
PJ=\varepsilon\left(rF'(w)wu^m-\left(2+mr^2wu^{m-1}\right)F'(w)w_r-rF''(w)w_r^2
-r\left(u^m+m(n+2)wu^{m-1}\right)F(w)\right),
\end{aligned}
\]
which, in conjunction with $F(w)=w^{m+1}$, $F'(w)=(m+1)w^m$, $F''(w)=m(m+1)w^{m-1}$ and $u=nw+rw_r$, entails that
\[
\begin{aligned}
PJ=-\varepsilon\left(2mrw^{m+2}u^{m-1}+\left(2(m+1)w^m+m^2r^2w^{m+1}u^{m-1}\right)w_r
+m(m+1)rw^{m-1}w_r^2\right).
\end{aligned}
\]
Now observe that $w_r=J-\varepsilon r w^{m+1}$ and $w_r^2=\left(w_r-\varepsilon r w^{m+1}\right)J+\varepsilon^2r^2w^{2m+2}$. Substituting these identities and collecting the terms involving $J$, one finds $PJ=H-\Gamma_mJ$, where
\[
\begin{aligned}
H=-2m\varepsilon r w^{m+2}u^{m-1}+2(m+1)\varepsilon^2r w^{2m+1}+m^2\varepsilon^2r^3w^{2m+2}u^{m-1}-m(m+1)\varepsilon^3r^3w^{3m+1}
\end{aligned}
\]
and
\[
\begin{aligned}
\Gamma_m:=\varepsilon\left(2(m+1)w^m+m^2r^2w^{m+1}u^{m-1}+m(m+1)rw^{m-1}
\left(w_r-\varepsilon r w^{m+1}\right)\right).
\end{aligned}
\]
Let $\theta:=\varepsilon r^2w^m$. By computation, we obtain
\[
H=\varepsilon r w^{2m+1}(m\theta-2)\left(m\left(\frac{u}{w}\right)^{m-1}
-(m+1)\varepsilon\right).
\]
Set $a_1:=-(n+1)/r-mrwu^{m-1}$, $a_2:=\Gamma_m-u^m-m(n+1)wu^{m-1}$ and define
\[
\begin{aligned}
\widetilde P\phi:=\phi_t-\phi_{rr}+a_1\phi_r+\left(\frac{n+1}{r^2}+a_2\right)\phi,
\end{aligned}
\]
which implies
\begin{equation}\label{eq:4.9}
\widetilde PJ =\varepsilon r w^{2m+1}(m\theta-2)\left(m\left(\frac{u}{w}\right)^{m-1}
-(m+1)\varepsilon\right) \quad \text{in } (0,1)\times(0,T).
\end{equation}

\noindent\textbf{Step 4. Nonlocal inequality and conclusion.}
Define
\[
M:=\max\left\{\max_{0\le r\le1}w(r,T_0),\sup_{T_0\le t<T}w(1,t)\right\}<\infty.
\]
Choose $\varepsilon>0$ such that
\begin{equation}\label{eq:4.9a}
0<\varepsilon<
\min\left\{
\frac{C_2}{2M^{m+1}},
\frac{C_3}{2M^{m+1}},
\frac{m}{2(m+1)}
\left(n-\frac2m\right)^{m-1}
\right\}.
\end{equation}
By \eqref{eq:4.5} and \eqref{eq:4.9a}, we have $J(r,T_0)=w_r(r,T_0)+\varepsilon r w^{m+1}(r,T_0)\le-C_2r+\varepsilon rM^{m+1}\le-C_2r/2\le0$ for all $0\le r\le1$. Similarly, \eqref{eq:4.6} and \eqref{eq:4.9a} imply $J(1,t)\le-C_3+\varepsilon M^{m+1}\le-C_3/2<0$ for all $T_0\le t<T$. Together with $J(0,t)=0$ for $0<t<T$, one obtains
\begin{equation}\label{eq:4.9b}
J(r,T_0)\le0\quad (0\le r\le1),\qquad J(0,t)=0\quad\text{and}\quad J(1,t)<0\quad (T_0\le t<T).
\end{equation}
We claim that
\begin{equation}\label{eq:4.10}
J(r,t)\le0,
\qquad 0\le r\le1,\quad T_0\le t<T.
\end{equation}
We first derive a nonlocal inequality for $J$. By \eqref{eq:4.8}, $w^{-m-1}J=-(w^{-m})_r/m+\varepsilon r$. Integration over $(0,r)$ yields
\[
\int_0^r w^{-m-1}(s,t)J(s,t)\,ds=\frac{w^{-m}(0,t)-w^{-m}(r,t)}m+\frac{\varepsilon r^2}{2},
\]
which gives
\[
m\theta-2=2mw^m(r,t)\left(-\frac{w^{-m}(0,t)}m+\int_0^r w^{-m-1}(s,t)J(s,t)\,ds\right).
\]
In view of Proposition \ref{p3.1} and \eqref{eq:3.10}, $w(0,t)=u(0,t)/n>0$ for $0<t<T$, and hence
\begin{equation}\label{eq:4.11}
(m\theta-2)_+
\le2mw^m(r,t)
\int_0^r w^{-m-1}(s,t)J_+(s,t)\,ds,
\end{equation}
where $\xi_+:=\max\{\xi,0\}$. Next, we estimate the right-hand side of \eqref{eq:4.9} at points where $J>0$.
Let $G:=m(u/w)^{m-1}-(m+1)\varepsilon$.
If $\theta\le 2/m$, then using \eqref{eq:3.10}, \eqref{eq:4.8}, and $J>0$, we obtain $u/w=n-\theta+rJ/w>n-2/m>0$. Therefore, by \eqref{eq:4.9a}, $G\ge m\left(n-2/m\right)^{m-1}-(m+1)\varepsilon>0$, which, together with $m\theta-2\le0$, yields $(m\theta-2)G\le0$.
If $\theta>2/m$, then $m\theta-2>0$. On the other hand, $u\le nw$ (see \eqref{eq:3.12}) implies $G\le mn^{m-1}$. Consequently, $(m\theta-2)G\le mn^{m-1}(m\theta-2)$. Combining both cases, we obtain $(m\theta-2)G\le mn^{m-1}(m\theta-2)_+$ whenever $J>0$.
Using \eqref{eq:4.9} and \eqref{eq:4.11}, one infers that
\begin{equation}\label{eq:4.12}
\widetilde PJ \le 2m^2n^{m-1}\varepsilon r w^{3m+1}(r,t) \int_0^r w^{-m-1}(s,t)J_+(s,t)\,ds \quad \text{in } (0,1)\times(T_0,T),
\end{equation}
where $J>0$. Fix any $S\in(T_0,T)$. By Proposition \ref{p3.1} and \eqref{eq:3.4}, $w$ is positive and continuous on $[0,1]\times[T_0,S]$. Hence there exist constants $0<c_S\le C_S<\infty$ such that $c_S\le w(r,t)\le C_S$. Moreover, $0 \le u \le nw$ and $rw_r = u - nw$ imply that $u$ and $rw_r$ are bounded on $[0,1]\times[T_0,S]$, so $a_2$ is bounded there.
We may therefore choose $K_S:=\max\left\{\|a_2\|_{L^\infty([0,1]\times[T_0,S])},2m^2 n^{m-1}\varepsilon C_S^{3m+1} c_S^{-m-1}\right\}>0$ such that $|a_2(r,t)|\le K_S$. Together with \eqref{eq:4.12}, this yields $\widetilde PJ(r,t)\le K_S\int_0^r J_+(s,t)\,ds$ whenever $J(r,t)>0$ and $T_0<t\le S$.
Let $\lambda:=2K_S+1$ and $Z(r,t):=e^{-\lambda(t-T_0)}J(r,t)$. Then $Z>0$ if and only if $J>0$. At such points,
\[
\begin{aligned}
Z_t-Z_{rr}+a_1Z_r +\left(\lambda+\frac{n+1}{r^2}+a_2\right)Z\le K_S\int_0^r Z_+(s,t)\,ds.
\end{aligned}
\]
Contrary to \eqref{eq:4.10}, suppose that $Z$ takes a positive value in $[0,1]\times[T_0,S]$. By continuity, $Z$ has a positive maximum at some point $(r_*,t_*)$ in this compact set. By \eqref{eq:4.9b}, we have $Z(r,T_0)\le0$, $Z(0,t)=0$ and $Z(1,t)<0$. Thus the maximum point satisfies $0<r_*<1$ and $T_0<t_*\le S$. At this point, $Z_t\ge0$, $Z_r=0$ and $Z_{rr}\le0$.
Furthermore, by the maximality of $Z(r_*,t_*)$, $\int_0^{r_*}Z_+(s,t_*)\,ds\le r_*Z(r_*,t_*)\le Z(r_*,t_*)$.
Therefore, at $(r_*,t_*)$, we obtain
\[
\begin{aligned}
0&\le Z_t-Z_{rr}+a_1Z_r\le\left(K_S-\lambda-\frac{n+1}{r_*^2}-a_2\right)Z(r_*,t_*) \le(2K_S-\lambda)Z(r_*,t_*) =-Z(r_*,t_*)<0,
\end{aligned}
\]
which yields a contradiction.
Thus $J\le0$ on $[0,1]\times[T_0,S]$. As $S<T$ was arbitrary, \eqref{eq:4.10} holds.
It follows that $w_r+\varepsilon r w^{m+1}\le0$, and therefore $(w^{-m})_r= -mw^{-m-1}w_r\ge m\varepsilon r$.
Integrating over $(0,r)$ gives
\begin{equation}\label{eq:4.13}
w^{-m}(r,t)\ge w^{-m}(0,t)+\frac{m\varepsilon}{2}r^2,\qquad 0\le r\le1,\quad T_0\le t<T.
\end{equation}
Using $u(r,t)\le nw(r,t)$ and $u(0,t)=nw(0,t)$, one has
\begin{equation}\label{eq:4.14}
u^{-m}(r,t)\ge u^{-m}(0,t)+\frac{m\varepsilon}{2n^m}r^2,\qquad
0\le r\le1,\quad T_0\le t<T,
\end{equation}
which gives
\[
u(r,t)\le \left(u^{-m}(0,t) +\frac{m\varepsilon}{2n^m}r^2 \right)^{-\frac 1m}.
\]
This, in conjunction with Proposition \ref{p3.1}, proves \eqref{eq:1.7}, and hence \eqref{eq:1.4} follows.
By Step 1 and interior parabolic estimates, the limit $U(x):=\lim_{t\to T}u(x,t)$ exists locally uniformly in $\mathbb R^n\setminus\{0\}$ and satisfies \eqref{eq:1.5}. As $2/m<n$, \eqref{eq:1.4} and the dominated convergence theorem yield $u(\cdot,t)\to U$ in $L^1(B_1)$ as $t\to T$.
If the blow-up is type I, then there exists $C_4>0$ such that
$u(0,t)\le C_4(T-t)^{-1/m}$ for $T_0\le t<T$. Thus $u^{-m}(0,t)\ge C_4^{-m}(T-t)$, and \eqref{eq:4.14} gives
\[
u(r,t)\le\left(C_{4}^{-m}(T-t)+\frac{m\varepsilon}{2n^m}r^2\right)^{-\frac 1m}\le C_{5}(T-t+r^2)^{-\frac1 m}, \qquad 0<r\le1,\quad T_0\le t<T
\]
with $C_{5}>0$. This proves \eqref{eq:1.9} and completes the proof of Theorem \ref{t1.1}.
\end{proof}

\section{Lower Estimates: Proof of Theorem \ref{t1.2}}\label{S4}

Throughout this section, we suppose the assumptions of Theorem \ref{t1.1} hold.
By Theorem \ref{t1.1}, \eqref{eq:3.4}, \eqref{eq:3.12} and $n>2/m$, there exists $C_1>0$ such that
\begin{equation}\label{eq:5.1}
u(r,t)\le nw(r,t)\le C_1 r^{-\frac2m},\qquad 0<r\le1,\quad 0<t<T.
\end{equation}
By Proposition \ref{p3.1} and \eqref{eq:3.4},
\begin{equation}\label{eq:5.2}
w(0,t)=\frac{u(0,t)}{n}=\frac1n\|u(\cdot,t)\|_{L^\infty(\mathbb R^n)}\to\infty
\qquad\text{as }t\to T.
\end{equation}
Combining \eqref{eq:3.7}, \eqref{eq:5.1} and \eqref{eq:5.2}, there exists $C_2>0$ such that
\begin{equation}\label{eq:5.3}
w(r,t)\le C_2\left(w^{-m}(0,t)+r^2\right)^{-\frac1m},
\qquad 0<r\le1,\quad 0<t<T.
\end{equation}
Next, consider the rescaled functions
\begin{equation}\label{eq:5.4}
(w_j,u_j)(y,s):=\lambda_j^{\frac2m}(w,u)\left(\lambda_j y,b_j+\lambda_j^2s\right),
\qquad \lambda_j\to0^+,\quad b_j\to T,\quad b_j\le T.
\end{equation}
When $b_j=T$, set $u(r,T):=U(r)$ and $w(r,T):=r^{-n}\int_0^r \rho^{n-1}U(\rho)\,d\rho$ for $r>0$.
By Theorem \ref{t1.1} and \eqref{eq:3.4}, $u$ and $w$ extend continuously to $(0,\infty)\times(0,T]$.
From \eqref{eq:3.5}, \eqref{eq:3.10}, \eqref{eq:3.12} and \eqref{eq:5.1}, along a subsequence we have $w_j\to V$ in $C^{2,1}_{\rm loc}((0,\infty)\times(-\infty,0])$ and $u_j\to Q$ locally uniformly, where $(V,Q)$ satisfies
\begin{equation}\label{eq:5.5}
\begin{cases}
\displaystyle V_s=V_{yy}+\frac{n+1}{y}V_y+VQ^m,\\[4pt]
0\le Q=nV+yV_y\le nV\le C_1 y^{-\frac2m},
\end{cases}
\qquad y>0,\quad -\infty<s\le0.
\end{equation}
Indeed, for any $0<y_1<y_2<\infty$ and $S>0$, \eqref{eq:3.10}, \eqref{eq:3.12} and \eqref{eq:5.1} imply that $w_j$, $(w_j)_y$ and $u_j$ are uniformly bounded on $[y_1/2,2y_2]\times[-S-1,0]$ for large $j$.
By interior parabolic $L^p$ estimates for \eqref{eq:3.5} with $p>3$ \cite[Theorem 48.1(i)]{QS2007} and parabolic Sobolev embedding \cite[Ch. II, Lemma 3.3]{LSU1968}, $w_j$ is uniformly bounded in $C^{1+\alpha,(1+\alpha)/2}([y_1,y_2]\times[-S,0])$ for some $\alpha\in(0,1)$.
Hence, by \eqref{eq:3.10}, $(w_j)_y$ and $u_j$ are uniformly bounded in $C^{\alpha,\alpha/2}([y_1,y_2]\times[-S,0])$.
Since $m\ge1$, the same holds for $w_ju_j^m$ by the mean value theorem.
As $y_1,y_2$ and $S$ are arbitrary, interior Schauder estimates \cite[Theorem 48.2(i) and Remark 48.3(i)]{QS2007} then yield uniform $C^{2+\alpha,1+\alpha/2}([y_1,y_2]\times[-S,0])$ bounds for $w_j$, and a diagonal argument gives the assertion.

To obtain the lower space-time estimate corresponding to \eqref{eq:5.3}, we need the following Liouville-type lemma for \eqref{eq:5.5}.

\begin{lemma}\label{l5.1}
Let $(V,Q)$ satisfy \eqref{eq:5.5}, and let $\varepsilon>0$ satisfy $n^{m-1}\varepsilon^m<2/m$. If
\begin{equation}\label{eq:5.6}
y^{\frac2m} V(y,s)\le\varepsilon,\qquad y\ge2,\quad s\le0,
\end{equation}
then $V\equiv0$.
\end{lemma}

\begin{proof}
Following the mass comparison idea used for $m=1$ in \cite[Section 4 and the proof of Corollary 2.8]{BKP2019}, we consider $y^nV$.
Using \eqref{eq:5.5}, we obtain $(y^nV)_y=y^{n-1}Q\ge0$ and
\[
(y^nV)_s=(y^nV)_{yy}+\left(\frac{1-n}{y}+yVQ^{m-1}\right)(y^nV)_y,
\]
where $Q^{m-1}:=1$ when $m=1$.
By \eqref{eq:5.5}, $0\le y^2VQ^{m-1}\le C_1^m/n$ on $(0,\infty)\times(-\infty,0]$, while \eqref{eq:5.6} gives $y^2VQ^{m-1}\le n^{m-1}y^2V^m\le n^{m-1}\varepsilon^m$ for $y\ge2$.
Hence there exists $b\in C^\infty((0,\infty))$ such that
\[
(y^nV)_s\le (y^nV)_{yy}+b(y)(y^nV)_y,\qquad
b(y)=\frac{1-n+n^{m-1}\varepsilon^m}{y}\quad\text{for }y\ge3.
\]
Fix $0<a<1$ and $R>3$. By \eqref{eq:5.5}, $0\le y^nV(y,s)\le C_1y^{n-2/m}$.
Let $H$ solve $H''+b(y)H'=0$ in $(a,R)$ with $H(a)=C_1a^{n-2/m}$ and $H(R)=C_1R^{n-2/m}$.
Choose $k>\|b\|_{L^\infty(a,R)}+1$ and $\delta>0$ small enough so that $2\delta\le k e^{k(a-R)}$.
For every $S>0$, define
\[
\Phi(y,s):=H(y)+C_1R^{n-\frac2m}e^{-\delta(s+S)}\left(2-e^{k(y-R)}\right),\qquad (y,s)\in[a,R]\times[-S,0].
\]
Using $k(k+b(y))e^{k(y-R)}\ge k e^{k(a-R)}\ge2\delta$ and $1\le 2-e^{k(y-R)}<2$ on $[a,R]$, we obtain $\Phi_s-\Phi_{yy}-b(y)\Phi_y\ge0$ in $(a,R)\times(-S,0]$.
Moreover, as $H>0$ on $[a,R]$ and $n>2/m$, we have $\Phi(a,s)\ge a^nV(a,s)$ and $\Phi(R,s)\ge R^nV(R,s)$ for $-S\le s\le0$, together with $\Phi(y,-S)\ge C_1R^{n-2/m}\ge y^nV(y,-S)$ for $a\le y\le R$.
Applying the comparison principle on $[a,R]\times[-S,0]$ and letting $S\to\infty$, we get $y^nV(y,s)\le H(y)$ for $a\le y\le R$ and $s\le0$.
Solving $H''+b(y)H'=0$ yields
\[
y^nV(y,s)\le C_1a^{n-\frac2m}
+C_1R^{n-\frac2m}
\frac{\displaystyle\int_a^y e^{-\int_a^z b(\xi)\,d\xi}\,dz}
     {\displaystyle\int_a^R e^{-\int_a^z b(\xi)\,d\xi}\,dz}.
\]
For $z\ge3$, using $b(\xi)=(1-n+n^{m-1}\varepsilon^m)/\xi$ for $\xi\ge3$, we have $e^{-\int_a^z b(\xi)\,d\xi}=C_3(a) z^{n-1-n^{m-1}\varepsilon^m}$ for some $C_3(a)>0$ independent of $z$ and $R$.
Since $n^{m-1}\varepsilon^m<2/m$, letting $R\to\infty$ yields $y^nV(y,s)\le C_1a^{n-2/m}$, and letting $a\to0$ gives $V(y,s)=0$.
\end{proof}

Using Lemma \ref{l5.1}, we now establish the following lower space-time estimate for $u$ near the blow-up point $(0,T)$.

\begin{lemma}\label{l5.2}
Under the assumptions of Theorem \ref{t1.1}, there exist $c>0$, $r_0\in(0,1)$ and $t_0\in(T/2,T)$ such that
\begin{equation}\label{eq:5.7}
u(r,t)\ge c\left(u^{-m}(0,t)+r^2\right)^{-\frac1m},
\qquad 0<r\le r_0,\quad t_0\le t<T.
\end{equation}
\end{lemma}

\begin{proof}
To prove \eqref{eq:5.7}, we first show that there exist $C_4>0$, $r_1\in(0,1)$ and $t_0\in(T/2,T)$ such that
\begin{equation}\label{eq:5.8}
w(r,t)\ge C_4\left(w^{-m}(0,t)+r^2\right)^{-\frac1m},
\qquad 0<r\le r_1,\quad t_0\le t<T.
\end{equation}
Assume for contradiction that \eqref{eq:5.8} fails.
Then there exist $r_j\to0^+$ and $t_j\to T$ such that
\[
\left(w^{-m}(0,t_j)+r_j^2\right)^{\frac{1}{m}}w(r_j,t_j)\to0.
\]
Set $R_j:=\left(w^{-m}(0,t_j)+r_j^2\right)^{1/2}$.
By \eqref{eq:5.2}, we have $R_j\to0$. Using $R_j\ge r_j$ together with \eqref{eq:3.7}, we obtain $0\le R_j^{2/m}w(R_j,t_j)\le R_j^{2/m}w(r_j,t_j)\to0$.
For large $j$, $R_j<1$ and $t_j-4R_j^2>0$.
Taking $\lambda_j=R_j$ and $b_j=t_j$ in \eqref{eq:5.4}, along a subsequence one obtains a solution $(V,Q)$ of \eqref{eq:5.5} with $V(1,0)=0$.
Since $V\ge0$ and $V_s-V_{yy}-(n+1)V_y/y\ge0$, the strong maximum principle yields $V\equiv0$ in $(0,\infty)\times(-\infty,0]$.
Hence, for every $a\in(0,1)$, \eqref{eq:5.4} gives
\begin{equation}\label{eq:5.9}
\sup_{\substack{aR_j\le r\le R_j\\ t_j-4R_j^2\le t\le t_j}}
r^{\frac2m}w(r,t)\to0.
\end{equation}
Next, set $\tau_0:=t_j$. For $k=0,1,\ldots$, if there exists $t\in[\tau_k-w^{-m}(0,\tau_k),\tau_k]$ such that $w(0,t)>2w(0,\tau_k)$, set $\tau_{k+1}:=t$.
Then $w(0,\tau_k)\ge2^kw(0,t_j)$ and
\[
t_j-\left(\tau_k-w^{-m}(0,\tau_k)\right)
\le\sum_{i=0}^k w^{-m}(0,\tau_i)
\le w^{-m}(0,t_j)\sum_{i\ge0}2^{-mi}
\le 2w^{-m}(0,t_j)\le2R_j^2.
\]
For large $j$, Proposition \ref{p3.2} gives $\sup_{t_j-2R_j^2\le t\le t_j}w(0,t)<\infty$, so this process stops after finitely many steps at some $\sigma_j\in[t_j-2R_j^2,t_j]$.
Set $\ell_j:=w^{-m/2}(0,\sigma_j)$.
Then $\ell_j\le R_j$ and $w(0,t)\le2w(0,\sigma_j)$ for all $\sigma_j-\ell_j^2\le t\le\sigma_j$ (see \cite[Lemma 5.1 and Remark 5.3(a)]{PQS2007}).
With $\lambda_j=\ell_j$ and $b_j=\sigma_j$ in \eqref{eq:5.4}, it follows from Remark \ref{r3.3}, \eqref{eq:3.7}, \eqref{eq:3.12} and \eqref{eq:3.13} that $\partial_s w_j-\tilde\Delta w_j=w_ju_j^m$ on $\mathbb R^{n+2}\times[-1,0]$, with $w_j(0,0)=1$, $0\le u_j\le nw_j\le2n$ and $0\le w_ju_j^m\le 2(2n)^m$.
Interior parabolic $L^p$ estimates \cite[Theorem 48.1(i)]{QS2007} with $p>n+4$ and parabolic Sobolev embedding \cite[Ch. II, Lemma 3.3]{LSU1968} show that $w_j$ is uniformly bounded in $C^{1+\alpha,(1+\alpha)/2}(\overline B_1\times[-1/2,0])$ for some $\alpha\in(0,1)$ and large $j$, where $B_1\subset\mathbb R^{n+2}$.
Combining this with $w_j(0,0)=1$ gives $b\in(0,1)$ independent of $j$ such that $w_j(b,0)\ge1/2$ for large $j$, namely
\begin{equation}\label{eq:5.10}
(b\ell_j)^{\frac2m}w(b\ell_j,\sigma_j)\ge\frac{b^{\frac2m}}{2}.
\end{equation}
Fix $0<\varepsilon<b^{2/m}/2$ such that $n^{m-1}\varepsilon^m<2/m$.
For $t_j-4R_j^2\le t\le t_j$, set
\begin{equation}\label{eq:5.10a}
\rho_j(t):=\max\left\{r\in[0,R_j]: r^{\frac2m}w(r,t)\ge\varepsilon\right\},
\end{equation}
with $\rho_j(t):=0$ if the set is empty.
From \eqref{eq:5.10} and \eqref{eq:5.10a}, $\rho_j(\sigma_j)\ge b\ell_j>0$, while \eqref{eq:5.9} implies $\rho_j(t)/R_j\to0$ uniformly on $[t_j-4R_j^2,t_j]$.
Passing to a subsequence, we may assume that $j\rho_j^2(t)\le R_j^2/4$ for all $t_j-4R_j^2\le t\le t_j$.
Now set $\tau_0:=\sigma_j$. For $k=0,1,\ldots$, if there exists $t\in[\tau_k-j\rho_j^2(\tau_k),\tau_k]$ such that $\rho_j(t)>2\rho_j(\tau_k)$, set $\tau_{k+1}:=t$.
Then $\rho_j(\tau_k)\ge2^k\rho_j(\sigma_j)>0$ and $\rho_j(\tau_i)\le2^{-(k-i)}\rho_j(\tau_k)$ for $0\le i\le k$, so
\[
\sigma_j-\left(\tau_k-j\rho_j^2(\tau_k)\right)
\le\sum_{i=0}^k j\rho_j^2(\tau_i)
\le\frac{R_j^2}{4}\sum_{i\ge0}4^{-i}=\frac{R_j^2}{3}.
\]
As $\sigma_j\ge t_j-2R_j^2$, this ensures $[\tau_k-j\rho_j^2(\tau_k),\tau_k]\subset[t_j-4R_j^2,t_j]$ at each step.
Moreover, $2^k\rho_j(\sigma_j)\le\rho_j(\tau_k)\le R_j$ forces this process to stop after finitely many steps at some $\theta_j\in[t_j-4R_j^2,t_j]$.
Then $\rho_j(\theta_j)>0$ and
\begin{equation}\label{eq:5.11}
t_j-4R_j^2\le\theta_j-j\rho_j^2(\theta_j)<\theta_j\le t_j,\quad
\rho_j(t)\le2\rho_j(\theta_j)\quad\text{for }\theta_j-j\rho_j^2(\theta_j)\le t\le\theta_j.
\end{equation}
Take $\lambda_j=\rho_j(\theta_j)$ and $b_j=\theta_j$ in \eqref{eq:5.4}.
From $\lambda_j/R_j\to0$ and \eqref{eq:5.11}, $\lambda_j\to0^+$ and $\theta_j\to T$, while \eqref{eq:5.10a} gives $w_j(1,0)=\lambda_j^{2/m}w(\lambda_j,\theta_j)\ge\varepsilon$.
Hence, along a subsequence, we obtain a solution $(V,Q)$ of \eqref{eq:5.5} with $V(1,0)\ge\varepsilon$.
For fixed $y>2$ and $s\le0$, one has $2\lambda_j<y\lambda_j<R_j$ and $-j\le s\le0$ for large $j$.
It then follows from \eqref{eq:5.10a} and \eqref{eq:5.11} that $y^{2/m}w_j(y,s)<\varepsilon$.
Letting $j\to\infty$ and using continuity at $y=2$ yields \eqref{eq:5.6}.
Lemma \ref{l5.1} then gives $V\equiv0$, contradicting $V(1,0)\ge\varepsilon$.
Thus \eqref{eq:5.8} holds.
Finally, following \cite[Lemma 7.2]{CS2026} (see also \cite[Section 5, Step 2]{SW2019}), we derive \eqref{eq:5.7} from \eqref{eq:5.8}.
Since $n>2/m$, fix $K>1$ such that $C_4K^{n-2/m}\ge2C_2$ and set $r_0:=r_1/K\in(0,1)$.
By Proposition \ref{p3.1}, \eqref{eq:3.4}, \eqref{eq:5.3} and \eqref{eq:5.8}, together with $w^{-m}(0,t)+K^2r^2\le K^2(w^{-m}(0,t)+r^2)$, one obtains
\[
\begin{aligned}
\frac{K^n-1}{n}u(r,t)&\ge K^nw(Kr,t)-w(r,t)\\
&\ge\left(C_4K^{n-\frac2m}-C_2\right)\left(w^{-m}(0,t)+r^2\right)^{-\frac1m}
\ge C_2\left(w^{-m}(0,t)+r^2\right)^{-\frac1m}
\end{aligned}
\]
for $0<r\le r_0$ and $t_0\le t<T$.
From \eqref{eq:5.2}, $w^{-m}(0,t)=n^mu^{-m}(0,t)$, which yields \eqref{eq:5.7}.
\end{proof}

We next prove Theorem \ref{t1.2}.
\begin{proof}[Proof of Theorem \ref{t1.2}]
\noindent\textup{(i)} From \eqref{eq:1.7} and Lemma \ref{l5.2}, it remains to extend \eqref{eq:5.7} to $0<r\le1$ and $T/2\le t<T$.
Using \eqref{eq:1.1} and \eqref{eq:3.8}, we have
\begin{equation}\label{eq:5.27}
u_t-u_{rr}-\left(\frac{n-1}{r}+mrwu^{m-1}\right)u_r
=u^{m+1}\ge0.
\end{equation}
By Proposition \ref{p3.1}, \eqref{eq:3.7} and \eqref{eq:5.1}, $(n-1)/r+mrwu^{m-1}$ is bounded on $[1/2,2]\times[t_0,T)$.
Set $f(r):=(r-1/2)^2(2-r)^2$.
Then $f>0$ on $(1/2,2)$, with $f=f'=0$ and $f''=9/2>0$ at $r=1/2$ and $r=2$.
Hence, by the boundedness of $(n-1)/r+mrwu^{m-1}$, there exists $K>0$ such that
\[
\left(\partial_t-\partial_r^2-\left(\frac{n-1}{r}+mrwu^{m-1}\right)\partial_r\right)
\left(e^{-K(t-t_0)}f(r)\right)\le0,
\qquad \frac12<r<2,\quad t_0<t<T.
\]
Proposition \ref{p3.1} provides $\delta>0$ such that $\delta f(r)\le u(r,t_0)$ for $1/2\le r\le2$.
As $f(1/2)=f(2)=0$, the comparison principle on $[1/2,2]\times[t_0,S]$ for arbitrary $S\in(t_0,T)$ gives $u(1,t)\ge(\delta/4)e^{-K(t-t_0)}$ for $t_0\le t<T$.
It then follows from Proposition \ref{p3.1} that $u(r,t)\ge u(1,t)\ge(\delta/4)e^{-K(T-t_0)}$ for $0\le r\le1$ and $t_0\le t<T$, while $(u^{-m}(0,t)+r^2)^{-1/m}\le r_0^{-2/m}$ for $r_0\le r\le1$.
Moreover, for $0<r\le1$ and $T/2\le t\le t_0$, Proposition \ref{p3.1} gives $u(r,t)\ge u(1,t)\ge\min_{T/2\le s\le t_0}u(1,s)>0$ and $(u^{-m}(0,t)+r^2)^{-1/m}\le u(0,t)\le\max_{T/2\le s\le t_0}u(0,s)<\infty$.
Hence, in view of \eqref{eq:5.7}, there exists $C_5>0$ such that
\begin{equation}\label{eq:5.28}
u(r,t)\ge C_5\left(u^{-m}(0,t)+r^2\right)^{-\frac1m},
\qquad 0<r\le1,\quad \frac T2\le t<T.
\end{equation}
Combining \eqref{eq:1.7} and \eqref{eq:5.28} yields \eqref{eq:1.11}.
Letting $t\to T$ in \eqref{eq:1.11} and using \eqref{eq:5.2}, we obtain \eqref{eq:1.6}.
At $x=0$, \eqref{eq:1.1} and Proposition \ref{p3.1} yield $u_t(0,t)\le u^{m+1}(0,t)$, so $\partial_t(u^{-m}(0,t))\ge-m$.
Integrating over $(t,t')$ and letting $t'\to T$, we get $u^{-m}(0,t)\le m(T-t)$ for $0<t<T$ from \eqref{eq:5.2}.
Hence \eqref{eq:5.28} gives
\[
u(x,t)\ge C_5\left(m(T-t)+|x|^2\right)^{-\frac1m}
\ge C_5m^{-\frac1m}\left(T-t+|x|^2\right)^{-\frac1m},
\qquad 0<|x|\le1,\quad \frac T2\le t<T,
\]
which completes the proof of \textup{(i)}.

\noindent\textup{(ii)} If the blow-up is type I, combining the lower bound in \textup{(i)} with \eqref{eq:1.9} yields \eqref{eq:1.12}.
\end{proof}

\section{Final Blow-up Profile: Proof of Theorem \ref{t1.6}}\label{S5}

For $R>0$ and $f\in C((0,R))$, its zero number is defined as the number of strict sign changes of $f$ in $(0,R)$:
\[
\begin{aligned}
z_{(0,R)}(f):=\sup\bigl\{k\in\mathbb N:\;&
\text{there are }0<r_0<\cdots<r_k<R\\
&\text{such that }f(r_i)f(r_{i+1})<0
\text{ for }i=0,\ldots,k-1\bigr\}.
\end{aligned}
\]
To prove Theorem \ref{t1.6}, we apply the zero number property to the function $2w/m + rw_r + 2(t-T)w_t$ on a finite interval $(0,R)$.

\begin{proof}[Proof of Theorem \ref{t1.6}]
\noindent\textbf{Step 1. Local estimates and terminal limits.}
By Theorem \ref{t1.1} and \eqref{eq:3.4}, we have
\begin{equation}\label{eq:6.1}
W(r):=r^{-n}\int_0^r s^{n-1}U(s)\,ds
=\lim_{t\to T}w(r,t),
\qquad 0<r<1.
\end{equation}
Moreover, \eqref{eq:3.10} yields
\begin{equation}\label{eq:6.2}
\lim_{t\to T}w_r(r,t)
=W'(r)=\frac{U(r)-nW(r)}{r},
\qquad 0<r<1.
\end{equation}
By Theorem \ref{t1.1}, \eqref{eq:3.4} and \eqref{eq:3.10}, we obtain
\begin{equation}\label{eq:6.3}
u(r,t)\le C_1r^{-\frac 2 m},\quad w(r,t)\le C_1r^{-\frac2 m},\quad
|w_r(r,t)|\le C_1r^{-1-\frac2 m},
\quad 0<r<1,\quad 0<t<T,
\end{equation}
for some $C_1>0$. Hence
\[
\left|w_t-w_{rr}\right|=\left|\frac{n+1}{r}w_r+wu^m\right|
\le \left((n+1)C_1+C_1^{m+1}\right)r^{-2-\frac 2 m}.
\]
Fix $0<a<b<1$ and choose $\rho>0$ such that $4\rho<\min\{a,1-b\}$ and $16\rho^2<T/2$.
For arbitrary $r_*\in[a,b]$ and $t_*\in[T/2,T)$, set $Q_\sigma:=(r_*-\sigma,r_*+\sigma)\times(t_*-\sigma^2,t_*)$ for $0<\sigma\le4\rho$. By \eqref{eq:6.3}, $w$ and $(n+1)w_r/r+wu^m$ are uniformly bounded in $Q_{4\rho}$.
Fix $p>3$ and $0<\gamma<1-3/p$. Below, $C_2(a,b),\ldots,C_5(a,b)>0$ denote constants independent of $r_*$ and $t_*$.
By interior parabolic $L^p$ estimates \cite[Theorem 48.1(i)]{QS2007} and parabolic Sobolev embedding \cite[Ch. II, Lemma 3.3]{LSU1968}, we obtain
\[
\|w\|_{W^{2,1}_p(Q_{2\rho})}+\|w\|_{C^{1+\gamma,\frac{1+\gamma}{2}}(Q_{2\rho})}\le C_2(a,b).
\]
Since $r\ge a-2\rho>0$ in $Q_{2\rho}$ and $m\ge1$, \eqref{eq:3.10} and the mean value theorem imply
\[
\|u\|_{C^{\gamma,\frac{\gamma}{2}}(Q_{2\rho})}+\left\|\frac{n+1}{r}w_r+wu^m\right\|_{C^{\gamma,\frac{\gamma}{2}}(Q_{2\rho})}\le C_3(a,b).
\]
By interior Schauder estimates \cite[Theorem 48.2(i) and Remark 48.3(i)]{QS2007}, one deduces
\[
\|w\|_{C^{2+\gamma,1+\frac{\gamma}{2}}(Q_\rho)}\le C_4(a,b).
\]
As $r_*$ and $t_*$ are arbitrary, it follows by continuity that
\begin{equation}\label{eq:6.4}
\sup_{\substack{a\le r\le b\\ T/2\le t<T}}
\bigl(|w(r,t)|+|w_r(r,t)|+|w_t(r,t)|\bigr)
\le C_5(a,b),
\qquad 0<a<b<1.
\end{equation}

\noindent\textbf{Step 2. The linearized scaling equation.}
For $\lambda>0$, define
\begin{equation}\label{eq:6.5}
w_\lambda(r,t):=\lambda^{\frac2m}w\bigl(\lambda r,T+\lambda^2(t-T)\bigr),\qquad (r,t)\in(0,\infty)\times\left(T-\frac{T}{\lambda^2},T\right).
\end{equation}
A direct computation using \eqref{eq:3.5} gives
\begin{equation}\label{eq:6.6}
\begin{aligned}
\partial_t w_\lambda-\partial_{rr}w_\lambda-\frac{n+1}{r}\partial_r w_\lambda&=w_\lambda\bigl(nw_\lambda+r\partial_r w_\lambda\bigr)^m,\qquad (r,t)\in(0,\infty)\times\left(T-\frac{T}{\lambda^2},T\right).
\end{aligned}
\end{equation}
Differentiating \eqref{eq:6.5} with respect to $\lambda$ and then setting $\lambda=1$ yields
\begin{equation}\label{eq:6.7}
\left.\partial_\lambda w_\lambda(r,t)\right|_{\lambda=1}=\frac2m w(r,t)+rw_r(r,t)+2(t-T)w_t(r,t).
\end{equation}
Differentiating \eqref{eq:6.6} with respect to $\lambda$, setting $\lambda=1$ and using \eqref{eq:6.7} and \eqref{eq:3.10}, one deduces
\begin{equation}\label{eq:6.8}
\begin{aligned}
\partial_t\left(\frac2m w+rw_r+2(t-T)w_t\right)&=\partial_{rr}\left(\frac2m w+rw_r+2(t-T)w_t\right)\\
&\quad+\left(\frac{n+1}{r}+mrwu^{m-1}\right)\partial_r\left(\frac2m w+rw_r+2(t-T)w_t\right)\\
&\quad+\left(u^m+mnwu^{m-1}\right)\left(\frac2m w+rw_r+2(t-T)w_t\right).
\end{aligned}
\end{equation}
By Remark \ref{r3.3} and \eqref{eq:3.6}, we also have
\begin{equation}\label{eq:6.9}
\left.\partial_r\left(\frac2m w+rw_r+2(t-T)w_t\right)\right|_{r=0}=0,\qquad 0<t<T.
\end{equation}

\noindent\textbf{Step 3. Existence of the limit of $r^{2/m}W(r)$.}
In view of \eqref{eq:6.1}, \eqref{eq:6.2}, \eqref{eq:6.4} and \eqref{eq:6.7}, we have
\begin{equation}\label{eq:6.10}
\frac2m w(r,t)+rw_r(r,t)+2(t-T)w_t(r,t)\to\frac2m W(r)+rW'(r)\quad\text{as }t\to T,\qquad 0<r<1.
\end{equation}
Moreover,
\begin{equation}\label{eq:6.11}
\frac{d}{dr}\left(r^{\frac2m}W(r)\right)=r^{\frac2m-1}\left(\frac2m W(r)+rW'(r)\right),\qquad 0<r<1.
\end{equation}
Thanks to \eqref{eq:6.11}, it suffices to consider the case $2W/m+rW'\not\equiv0$ in $(0,1)$. Choose $R\in(0,1)$ satisfying $2W(R)/m+RW'(R)\ne0$.
By \eqref{eq:6.10}, there exists $t_0\in(0,T)$ such that
\begin{equation}\label{eq:6.12}
\left|\frac2m w(R,t)+Rw_r(R,t)+2(t-T)w_t(R,t)\right|\ge\frac12\left|\frac2m W(R)+RW'(R)\right|>0,\qquad t_0\le t<T.
\end{equation}
Fix $t_1\in(t_0,T)$. For any $S\in(t_1,T)$, Remark \ref{r3.3} implies that the functions $2w/m+rw_r+2(t-T)w_t$, $mwu^{m-1}$ and $u^m+mnwu^{m-1}$ have smooth radial extensions to $\overline B_R\times[t_0,S]\subset\mathbb R^{n+2}\times(0,T)$. Applying the zero number property \cite[Theorem 52.28 and Remark 52.29(i)]{QS2007} to \eqref{eq:6.8} and using \eqref{eq:6.7}, \eqref{eq:6.9} and \eqref{eq:6.12}, one obtains
\begin{equation}\label{eq:6.13}
z_{(0,R)}\left(\left.\partial_\lambda w_\lambda(\cdot,t)\right|_{\lambda=1}\right)
\le z_{(0,R)}\left(\left.\partial_\lambda w_\lambda(\cdot,t_1)\right|_{\lambda=1}\right)<\infty
\end{equation}
for all $t_1\le t<T$, as $S<T$ is arbitrary. The function $2W/m+rW'$ has only finitely many strict sign changes in $(0,R)$. Indeed, from \eqref{eq:6.10}, its signs at any finite sequence of points where it takes alternating nonzero values are preserved by $2w/m+rw_r+2(t-T)w_t$ for $t$ sufficiently close to $T$, and the assertion follows from \eqref{eq:6.13}.
Consequently, $2W(r)/m+rW'(r)$ is either nonnegative or nonpositive for all sufficiently small $r>0$. Together with \eqref{eq:6.11}, this implies that $r^{2/m}W(r)$ is monotone near zero. On the other hand, Theorem \ref{t1.1}, \eqref{eq:6.1} and $n>2/m$ yield
\begin{equation}\label{eq:6.14}
0\le r^{\frac2m}W(r)=r^{\frac2m-n}\int_0^r s^{n-1}U(s)\,ds\le C_6,\qquad 0<r<1,
\end{equation}
for some $C_6>0$. Thus, in either case, \eqref{eq:6.14} implies that the following limit exists
\begin{equation}\label{eq:6.15}
\lim_{r\to 0}r^{\frac2m}W(r)\in[0,\infty).
\end{equation}

\noindent\textbf{Step 4. Asymptotic profile of $U$.}
Fix $\lambda>1$. By \eqref{eq:6.1} and the radial monotonicity of $U$, integration over $(r,\lambda r)$ and $(r/\lambda,r)$ gives
\begin{equation}\label{eq:6.16}
\frac{n\left(\lambda^nW(\lambda r)-W(r)\right)}{\lambda^n-1}\le U(r)\le\frac{n\left(W(r)-\lambda^{-n}W\left(\frac r \lambda\right)\right)}{1-\lambda^{-n}}, \qquad 0<r<1/\lambda.
\end{equation}
Multiplying \eqref{eq:6.16} by $r^{2/m}$ and letting $r\to 0$, we obtain from \eqref{eq:6.15} that
\begin{equation}\label{eq:6.17}
\frac{n\left(\lambda^{n-\frac2m}-1\right)}{\lambda^n-1}\lim_{r\to0}r^{\frac2m}W(r)
\le\liminf_{r\to 0}r^{\frac2m}U(r)
\le\limsup_{r\to0}r^{\frac2m}U(r)
\le\frac{n\left(1-\lambda^{-\left(n-\frac2m\right)}\right)}{1-\lambda^{-n}}\lim_{r\to 0}r^{\frac2m}W(r).
\end{equation}
Letting $\lambda\to1$ in \eqref{eq:6.17}, one concludes that
\begin{equation}\label{eq:6.18}
\lim_{r\to 0}r^{\frac2m}U(r)=\left(n-\frac2m\right)\lim_{r\to0}r^{\frac2m}W(r)=:L\in[0,\infty).
\end{equation}
By \eqref{eq:1.6} in Theorem \ref{t1.2}\textup{(i)} and \eqref{eq:6.18}, we have $L>0$, and hence $U(r)=(1+o(1))Lr^{-2/m}$ as $r\to0$.
\end{proof}

\section{Automatic Type I Blow-up: Proof of Theorem \ref{t1.7}}\label{S6}

Throughout this section, we retain the zero number notation $z_J(f)$ from Section \ref{S5} for any open interval $J\subset(0,\infty)$. Consider the stationary equation associated with \eqref{eq:3.5},
\begin{equation}\label{eq:7.1}
V''+\frac{n+1}{r}V'+V(nV+rV')^m=0,\qquad r>0,
\end{equation}
which admits the singular solution
\begin{equation}\label{eq:7.2}
W_*(r):=\left(\frac2m\left(n-\frac2m\right)^{1-m}\right)^{\frac1m}r^{-\frac2m},\qquad r>0,
\end{equation}
satisfying $nW_*+rW_*'=(n-2/m)W_*$.

\begin{proof}[Proof of Theorem \ref{t1.7}]
At the spatial maximum $r=0$ of $w$, \eqref{eq:3.5}, \eqref{eq:3.6} and \eqref{eq:3.10} give $w_t(0,t)\le n^m w^{m+1}(0,t)$, whence
\begin{equation}\label{eq:7.3}
\partial_t\bigl(w^{-m}(0,t)\bigr)\ge -mn^m,\qquad 0<t<T.
\end{equation}
Integrating \eqref{eq:7.3} over $(t,t')$ and letting $t'\to T$ yields, by \eqref{eq:5.2},
\begin{equation}\label{eq:7.4}
w^{-m}(0,t)\le mn^m(T-t),\qquad 0<t<T.
\end{equation}

\noindent\textbf{Step 1. Zero number properties of $w_t$ and $w-W_*$.}
Theorem \ref{t1.1} gives $B(u_0)=\{0\}$. Therefore, for every $\rho>0$, Proposition \ref{p3.1} and \eqref{eq:3.8} yield $\sup_{t\in(0,T)}w(\rho,t)<\infty$. Together with \eqref{eq:3.7}, \eqref{eq:3.10} and \eqref{eq:3.12}, this implies $u,w,w_r\in L^\infty([\rho,\infty)\times(0,T))$. As in Step 1 of the proof of Theorem \ref{t1.6}, parabolic regularity then shows that $w$ extends to a function in $C^{2,1}((0,\infty)\times(0,T])$ satisfying \eqref{eq:3.5} on $(0,\infty)\times\{T\}$.
We claim that $V:=w(\cdot,T)$ is not a solution of \eqref{eq:7.1}.
Assume for contradiction that it is. By Theorem \ref{t1.1} and \eqref{eq:3.10}, we have $U=nV+rV'$ on $(0,\infty)$.
From $0\le U\le nV$ and \eqref{eq:7.1}, we obtain $U'=-rVU^m\le -rU^{m+1}/n\le0$ on $(0,\infty)$.
Thus $U$ is nonincreasing. Fix $r>0$. If $U(r)>0$, then $U>0$ on $[r/2,r]$, and integrating $(U^{-m})'(s)\ge ms/n$ over $[r/2,r]$ yields $U(r)\le (8n/(3m))^{1/m}r^{-2/m}$, which also holds if $U(r)=0$.
Integrating $(s^nV(s))'=s^{n-1}U(s)$ over $[1,r]$ for $r\ge1$, together with $n>2/m$, entails that $V(r)=O(r^{-2/m})$ as $r\to\infty$.
For each $\rho>0$, define $Q_\rho:=(\mathbb R^{n+2}\setminus B_\rho)\times[T/2,T]$ and $z(\tilde x,t):=w(|\tilde x|,t)-V(|\tilde x|)$.
Then $w,u,V,U\in L^\infty(Q_\rho)$, and Remark \ref{r3.3} gives $z_t-\tilde\Delta z=wu^m-VU^m$ in $Q_\rho$ with $z(\cdot,T)\equiv0$.
On $\{w>2V\}$ we have $V<z$ and $w<2z$, whence $|wu^m-VU^m|\le C_\rho|z|$.
On $\{w\le 2V\}$ we have $u,U\le 2nV$, so the mean value theorem and $u-U=nz+rz_r$ yield
\begin{equation}\label{eq:7.5}
|wu^m-VU^m|\le u^m|z|+m(2n)^{m-1}V^m\bigl(n|z|+r|z_r|\bigr)\le C_\rho\bigl(|z|+|z_r|\bigr),
\end{equation}
since $rV^m=O(r^{-1})$ as $r\to\infty$.
Together with the bound on $\{w>2V\}$, \eqref{eq:7.5} shows that $z\in L^\infty(Q_\rho)$ satisfies $|z_t-\tilde\Delta z|\le C_\rho(|z|+|\tilde\nabla z|)$ in $Q_\rho$ and $z(\cdot,T)\equiv0$.
It follows from backward uniqueness in exterior domains \cite[Theorem 1]{ESS2003} (see also \cite[Proposition 8.4]{CS2026}) that $w\equiv V$ in $Q_\rho$.
Letting $\rho\to0$ gives $w(r,t)=V(r)=w(r,T/2)$ on $(0,\infty)\times[T/2,T)$, hence $w(0,t)=w(0,T/2)$ on $[T/2,T)$, contradicting \eqref{eq:5.2}.
Therefore $V$ does not solve \eqref{eq:7.1}, so $w_t(\cdot,T)\ne0$ on some open interval $I\subset(0,\infty)$, where $V\not\equiv W_*$ by \eqref{eq:3.5} and \eqref{eq:7.1}.
By continuity, there exist $R\in I$ and $\tau\in(0,T)$ such that $w_t(R,t)\ne0$ and $w(R,t)\ne W_*(R)$ for all $t\in[\tau,T]$.
Differentiating \eqref{eq:3.5} in $t$ and using \eqref{eq:3.10}, we see that $w_t$ solves
\begin{equation}\label{eq:7.6}
(w_t)_t-(w_t)_{rr}=\left(\frac{n+1}{r}+mrwu^{m-1}\right)(w_t)_r+\bigl(u^m+mnwu^{m-1}\bigr)w_t.
\end{equation}
For each $S\in(\tau,T)$, Remark \ref{r3.3} implies that $w_t$, $mwu^{m-1}$ and $u^m+mnwu^{m-1}$ have smooth radial extensions to $\overline B_R\times[\tau,S]\subset\mathbb R^{n+2}\times(0,T)$.
Applying the zero number property \cite[Theorem 52.28 and Remark 52.29(i),(ii)]{QS2007} to \eqref{eq:7.6} for arbitrary $S\in(\tau,T)$, we deduce that $z_{(0,R)}(w_t(\cdot,t))$ is finite and nonincreasing on $(\tau,T)$, and drops strictly at every $t\in(\tau,T)$ where $w_t(\cdot,t)$ admits a degenerate zero in $[0,R)$.
Hence $z_{(0,R)}(w_t(\cdot,t))$ is constant on $(t_1,T)$ for some $t_1\in(\tau,T)$. Fix $t_0\in(t_1,T)$.
From \eqref{eq:3.6} we have $(w_t)_r(0,t)=0$, so $w_t(0,t)\ne0$ on $[t_0,T)$. By continuity and \eqref{eq:5.2}, this yields
\begin{equation}\label{eq:7.7}
w_t(0,t)>0,\quad w_t(R,t)\ne0\quad\text{and}\quad z_{(0,R)}\bigl(w_t(\cdot,t)\bigr)\text{ is constant on }[t_0,T).
\end{equation}
Next, for each $S\in(t_0,T)$, since $\lim_{r\to0}W_*(r)=\infty$ by \eqref{eq:7.2} and $w$ is bounded on $[0,R]\times[\tau,S]$, there exists $\eta\in(0,R)$ such that $w<W_*$ on $(0,\eta]\times[\tau,S]$, and hence $z_{(0,R)}(w(\cdot,t)-W_*)=z_{(\eta,R)}(w(\cdot,t)-W_*)$ for $t\in[\tau,S]$.
Moreover, we write
\begin{equation}\label{eq:7.8}
u^m-\left(\left(n-\frac{2}{m}\right)W_*\right)^m =m\left(u-\left(n-\frac{2}{m}\right)W_*\right)
\int_0^1\left(\theta u+(1-\theta)\left(n-\frac{2}{m}\right)W_*\right)^{m-1}\,d\theta.
\end{equation}
Subtracting \eqref{eq:7.1} for $W_*$ from \eqref{eq:3.5} and using \eqref{eq:7.8}, we obtain a linear parabolic equation for $w-W_*$ on $[\eta,R]\times[\tau,S]$ with smooth coefficients and nonvanishing values at $r=\eta,R$.
As $S\in(t_0,T)$ is arbitrary, the zero number property on $(\eta,R)\times(\tau,S)$ gives
\begin{equation}\label{eq:7.9}
z_{(0,R)}\bigl(w(\cdot,t)-W_*\bigr)\le z_{(0,R)}\bigl(w(\cdot,t_0)-W_*\bigr)=:N<\infty,\qquad t_0\le t<T.
\end{equation}

\noindent\textbf{Step 2. Rescaling to a regular steady state.}
Assume for contradiction that \eqref{eq:1.13} fails, so that $\limsup_{t\to T}(T-t)w^m(0,t)=\infty$ by \eqref{eq:5.2}.
In view of \eqref{eq:7.7}, there exists a sequence $t_j\to T$ in $(t_0,T)$ such that $w_t(0,t_j)/w^{m+1}(0,t_j)\to0$. Otherwise, $w_t(0,t)\ge cw^{m+1}(0,t)$ near $T$ for some $c>0$, and integration would give $(T-t)w^m(0,t)\le(mc)^{-1}$.
Let $\lambda_j:=w^{-m/2}(0,t_j)$, so that $\lambda_j\to0$ by \eqref{eq:5.2}, and define the rescaled functions
\begin{equation}\label{eq:7.10}
(w_j,u_j)(r,s):=w^{-1}(0,t_j)(w,u)\bigl(\lambda_jr,t_j+\lambda_j^2s\bigr).
\end{equation}
By \eqref{eq:7.10}, $(w_j,u_j)$ solves \eqref{eq:3.5} and \eqref{eq:5.27} in $(r,s)$, with $w_j(0,0)=1$, $u_j(0,0)=n$ and $\partial_s w_j(0,0)=w^{-m-1}(0,t_j)w_t(0,t_j)\to0$.
Set $s^*:=(2mn^m)^{-1}\in(0,1)$. From \eqref{eq:7.4} we have $(T-t_j)/\lambda_j^2\ge(mn^m)^{-1}=2s^*$, so $t_j+\lambda_j^2s^*<T$ for all $j$, while $t_j-\lambda_j^2\ge t_0$ for large $j$.
Using \eqref{eq:3.7} and \eqref{eq:7.7}, we obtain $w_j\le1$ for $-1\le s\le0$ and large $j$.
For $0\le s\le s^*$, integrating \eqref{eq:7.3} over $[t_j,t_j+\lambda_j^2s]$ gives $w^{-m}(0,t_j+\lambda_j^2s)\ge w^{-m}(0,t_j)/2$, and hence $w_j\le 2^{1/m}$ by \eqref{eq:3.7}.
Together with \eqref{eq:3.12}, this yields
\[
0<u_j\le nw_j\le n2^{\frac1m} \qquad \text{on }\mathbb R^n\times[-1,s^*]
\]
for large $j$.
From \eqref{eq:1.1} and \eqref{eq:3.8}, $u_j$ satisfies $\partial_s u_j=\Delta u_j+b_j\cdot\nabla u_j+f_j$, where $b_j:=mw_ju_j^{m-1}x$ and $f_j:=u_j^{m+1}$. It follows that $b_j$ and $f_j$ are uniformly bounded on $B_K\times(-1,s^*)$ for every $K>0$.
Interior parabolic $L^p$ estimates \cite[Theorem 48.1(i)]{QS2007} with $p>n+2$ and parabolic Sobolev embedding \cite[Ch. II, Lemma 3.3]{LSU1968} yield uniform local $C^{1+\alpha,(1+\alpha)/2}$ bounds for $u_j$ on $\mathbb R^n\times(-1,s^*)$.
By \eqref{eq:3.4} and \eqref{eq:7.10}, we have
\begin{equation}\label{eq:7.11}
w_j(x,s)=\int_0^1\sigma^{n-1}u_j(\sigma x,s)\,d\sigma,
\end{equation}
so the same uniform local $C^{1+\alpha,(1+\alpha)/2}$ bounds hold for $w_j$. Since $m\ge1$, both $b_j$ and $f_j$ are uniformly locally H\"older continuous on $\mathbb R^n\times(-1,s^*)$.
It then follows from interior Schauder estimates \cite[Theorem 48.2(i) and Remark 48.3(i)]{QS2007} that $(w_j,u_j)$ converges along a subsequence in $C^{2,1}_{\mathrm{loc}}(\mathbb R^n\times(-1,s^*))$ to a solution $(\bar w,\bar u)$ of \eqref{eq:3.5} and \eqref{eq:5.27}.
Since $\bar u(0,0)=n$, continuity entails $\bar u(0,-\delta)>0$ for some $\delta\in(0,s^*)$, and the strong maximum principle yields $\bar u>0$ in $\mathbb R^n\times(-\delta,\delta)$.
Hence $\liminf_{j\to\infty}\inf_{\mathcal Q} u_j>0$ for every compact cylinder $\mathcal Q\subset\mathbb R^n\times(-\delta,\delta)$.
Differentiating \eqref{eq:7.11} together with repeated interior Schauder estimates for $u_j$ yields $(w_j,u_j)\to(\bar w,\bar u)$ in $C^\infty_{\mathrm{loc}}(\mathbb R^n\times(-\delta,\delta))$. In particular,
\begin{equation}\label{eq:7.12}
\partial_s w_j\to\partial_s\bar w\qquad\text{in }C^{1,0}_{\mathrm{loc}}\bigl([0,\infty)\times(-\delta,\delta)\bigr).
\end{equation}
We next show that $\partial_s\bar w(\cdot,0)\equiv0$, following \cite[Lemma 8.3]{CS2026}.
If not, then there exist $A>0$ and $\varepsilon\in(0,\delta)$ such that
\begin{equation}\label{eq:7.13}
\partial_s\bar w(A,s)\ne0,\qquad |s|\le\varepsilon.
\end{equation}
The smooth radial function $\partial_s\bar w$ solves \eqref{eq:7.6} with the limiting coefficients and has a degenerate zero at $(0,0)$, since $\partial_s\bar w(0,0)=\partial_r\partial_s\bar w(0,0)=0$.
It then follows from the zero number property \cite[Theorem 52.28 and Remark 52.29(i)]{QS2007} that $z_{(0,A)}(\partial_s\bar w(\cdot,s))$ drops strictly at $s=0$.
In particular, we may fix $-\varepsilon<s_1<0<s_2<\varepsilon$ such that all zeros of $\partial_s\bar w(\cdot,s_i)$ in $[0,A]$ are simple for $i=1,2$ and
\begin{equation}\label{eq:7.14}
z_{(0,A)}\bigl(\partial_s\bar w(\cdot,s_1)\bigr)\ge z_{(0,A)}\bigl(\partial_s\bar w(\cdot,s_2)\bigr)+1.
\end{equation}
For all sufficiently large $j$, we have $\lambda_jA<R$ and $t_j+\lambda_j^2s_1>t_0$, and \eqref{eq:7.12}--\eqref{eq:7.14} yield
\begin{equation}\label{eq:7.15}
z_{(0,\lambda_jA)}\bigl(w_t(\cdot,t_j+\lambda_j^2s_1)\bigr)\ge z_{(0,\lambda_jA)}\bigl(w_t(\cdot,t_j+\lambda_j^2s_2)\bigr)+1.
\end{equation}
On the other hand, \eqref{eq:7.12} and \eqref{eq:7.13} imply that $w_t(\lambda_jA,t_j+\lambda_j^2s)\ne0$ for $|s|\le\varepsilon$ and large $j$.
Together with $w_t(R,t)\ne0$ on $[t_0,T)$ from \eqref{eq:7.7}, the zero number property on $(\lambda_jA,R)$ yields
\begin{equation}\label{eq:7.16}
z_{(\lambda_jA,R)}\bigl(w_t(\cdot,t_j+\lambda_j^2s_1)\bigr)\ge z_{(\lambda_jA,R)}\bigl(w_t(\cdot,t_j+\lambda_j^2s_2)\bigr).
\end{equation}
Because $w_t(\lambda_jA,t_j+\lambda_j^2s_i)\ne0$ for $i=1,2$, adding \eqref{eq:7.15} and \eqref{eq:7.16} gives
\[
z_{(0,R)}\bigl(w_t(\cdot,t_j+\lambda_j^2s_1)\bigr)\ge z_{(0,R)}\bigl(w_t(\cdot,t_j+\lambda_j^2s_2)\bigr)+1,
\]
contradicting \eqref{eq:7.7}.
It follows that $\partial_s\bar w(\cdot,0)\equiv0$, so $W_1:=\bar w(\cdot,0)$ is a global regular solution of \eqref{eq:7.1} with $W_1(0)=1$, $W_1'(0)=0$ and $Q:=\bar u(\cdot,0)=nW_1+rW_1'>0$.

\noindent\textbf{Step 3. Intersections with $W_*$ and conclusion.}
Set $\xi=\log r$, $X(\xi)=W_1(r)/W_*(r)>0$ and $Y(\xi)=Q(r)/\bigl((n-2/m)W_*(r)\bigr)>0$.
From $rW_1'=Q-nW_1$ and $Q'=-rW_1Q^m$, the functions $X$ and $Y$ satisfy
\begin{equation}\label{eq:7.17}
\begin{cases}
X'=\left(n-\dfrac2m\right)(Y-X),\\[6pt]
Y'=\dfrac2m Y\bigl(1-XY^{m-1}\bigr),
\end{cases}
\end{equation}
where $X'=dX/d\xi$ and $Y'=dY/d\xi$. Moreover,
\begin{equation}\label{eq:7.18}
\frac{d}{d\xi}E(X,Y)
=-(X-1)^2-X(Y-1)\bigl(Y^{m-1}-1\bigr)\le0,
\end{equation}
where
\begin{equation}\label{eq:7.19}
E(X,Y):=\frac{(X-1)^2}{2\left(n-\frac 2 m\right)}+\frac m2(Y-1-\log Y).
\end{equation}
Since $W_1(0)=1$, $Q(0)=n$ and $\lim_{r\to0}W_*(r)=\infty$ by \eqref{eq:7.2}, the solution $(X,Y)$ of \eqref{eq:7.17} satisfies $\lim_{\xi\to-\infty}(X(\xi),Y(\xi))=(0,0)$.
The points $(0,0)$ and $(1,1)$ are the equilibrium points of \eqref{eq:7.17} in $[0,\infty)^2$. The function $E$ satisfies $E(1,1)=0$ and $E(X,Y)\to\infty$ as $X+Y+Y^{-1}\to\infty$.
The eigenvalues of the linearized system of \eqref{eq:7.17} around $(1,1)$ are
\[
\frac{-\left(n+2-\frac4m\right)\pm\sqrt{\left(n-2-\frac4m\right)^2-\frac{16}m}}{2},
\]
which are nonreal with negative real part since $2+4/m-4/\sqrt m\le2<3\le n<2+4/m+4/\sqrt m$.
Then, from \eqref{eq:7.17}--\eqref{eq:7.19}, as in \cite[Lemma 2.4]{MS2011}, we observe that $\lim_{\xi\to\infty}(X(\xi),Y(\xi))=(1,1)$ and that $X(\xi)-1$ changes sign infinitely many times as $\xi\to\infty$.
We can thus pick $0<r_0<\cdots<r_{N+1}$ such that $(W_1-W_*)(r_i)(W_1-W_*)(r_{i+1})<0$ for $i=0,\ldots,N$.
By \eqref{eq:7.2} and \eqref{eq:7.10}, we have $w^{-1}(0,t_j)W_*(\lambda_jr)=W_*(r)$. Since $w_j(\cdot,0)\to W_1$ locally uniformly, for all sufficiently large $j$ one deduces $\lambda_jr_{N+1}<R$ and
\begin{equation}\label{eq:7.20}
\bigl(w(\lambda_jr_i,t_j)-W_*(\lambda_jr_i)\bigr)\bigl(w(\lambda_jr_{i+1},t_j)-W_*(\lambda_jr_{i+1})\bigr)<0,\qquad i=0,\ldots,N.
\end{equation}
From \eqref{eq:7.20}, we obtain $z_{(0,R)}(w(\cdot,t_j)-W_*)\ge N+1$, contradicting \eqref{eq:7.9} and proving \eqref{eq:1.13}.
\end{proof}

\section{Final Profile and Blow-up Types: Proofs of Theorems \ref{t1.8} and \ref{t1.11}}\label{S8}

\begin{proof}[Proof of Theorem \ref{t1.8}]
\noindent\textbf{Step 1. Uniqueness of the rescaled limit and the case $L=L_*$.}
As in \eqref{eq:5.4} with $b_j=T$, for $\lambda>0$ we consider the rescaled functions
\[
(w_\lambda,u_\lambda)(y,s):=\lambda^{\frac2m}(w,u)(\lambda y,T+\lambda^2s),
\qquad (y,s)\in\left([0,\infty)\times\left(-\frac{T}{\lambda^2},0\right]\right)\setminus\{(0,0)\}.
\]
From \eqref{eq:5.4}--\eqref{eq:5.5}, \eqref{eq:6.1} and \eqref{eq:6.18}, any sequence $\lambda\to0^+$ admits a subsequence converging to a solution $(V,Q)$ of \eqref{eq:5.5} satisfying
\begin{equation}\label{eq:9.1}
V(y,0)=\frac{L}{n-\frac2m}y^{-\frac2m},\qquad y>0.
\end{equation}
Let $(V_i,Q_i)$, $i=1,2$, be two solutions of \eqref{eq:5.5} satisfying \eqref{eq:9.1}, and set $Z:=V_1-V_2$.
Arguing as in \eqref{eq:7.5} and using \eqref{eq:5.5}, one obtains
\[
\begin{aligned}
|V_1Q_1^m-V_2Q_2^m|
&\le Q_1^m|Z|+mV_2\left(C_1y^{-\frac2m}\right)^{m-1}(n|Z|+y|Z_y|)\\
&\le C_1^m\left((m+1)y^{-2}|Z|+\frac{m}{n}y^{-1}|Z_y|\right).
\end{aligned}
\]
By Remark \ref{r3.3}, regarding $Z$ as a radial function in $\mathbb R^{n+2}$, we see that for any $\rho,S>0$ there exists $C_\rho>0$ such that
\[
|Z_s-\tilde\Delta Z|\le C_\rho\bigl(|Z|+|\tilde\nabla Z|\bigr)
\qquad\text{in }(\mathbb R^{n+2}\setminus B_\rho)\times[-S,0].
\]
From \eqref{eq:5.5}, $Z$ is bounded there, and $Z(\cdot,0)=0$ by \eqref{eq:9.1}.
Then, it follows from backward uniqueness in exterior domains \cite[Theorem 1]{ESS2003} (see also \cite[Proposition 8.4]{CS2026}) that $Z\equiv0$ in $(\mathbb R^{n+2}\setminus B_\rho)\times[-S,0]$.
Since $\rho,S>0$ are arbitrary, we have $V_1\equiv V_2$.
Thus \eqref{eq:5.5} and \eqref{eq:9.1} determine $(V,Q)$ uniquely, so
\begin{equation}\label{eq:9.2}
(w_\lambda,u_\lambda)\to(V,Q)\quad\text{locally uniformly in }(0,\infty)\times(-\infty,0]
\quad\text{as }\lambda\to0^+.
\end{equation}
For each $k>0$, the rescaled function $k^{2/m}V(ky,k^2s)$ satisfies \eqref{eq:5.5} and \eqref{eq:9.1}, so uniqueness gives $k^{2/m}V(ky,k^2s)=V(y,s)$.
Taking $k=(-s)^{-1/2}$ for $s<0$, we obtain
\begin{equation}\label{eq:9.3}
V(y,s)=(-s)^{-\frac1m}\Psi\left(\frac{y}{\sqrt{-s}}\right),
\qquad \Psi(y):=V(y,-1),\qquad s<0.
\end{equation}
Now assume that $L=L_*$.
It follows from \eqref{eq:1.14}, \eqref{eq:7.2} and \eqref{eq:9.1} that $V(\cdot,0)=W_*$.
Since $W_*$ is a stationary solution of \eqref{eq:5.5} with $Q=(n-2/m)W_*$ and $nW_*=nV(\cdot,0)\le C_1y^{-2/m}$, the uniqueness proved above yields $V\equiv W_*$ on $(0,\infty)\times(-\infty,0]$.
Taking $\lambda=\sqrt{T-t}$ and $s=-1$ in \eqref{eq:9.2} and using \eqref{eq:3.7}, for every $y>0$ one has
\[
\liminf_{t\to T}(T-t)^{\frac1m}w(0,t)
\ge\lim_{t\to T}(T-t)^{\frac1m}w\bigl(y\sqrt{T-t},t\bigr)=W_*(y).
\]
Letting $y\to0^+$ and using \eqref{eq:5.2} and \eqref{eq:7.2}, we obtain \textup{(iii)}.
Thus \textup{(ii)} implies \textup{(iii)}, and \textup{(iii)} immediately implies \textup{(i)}.

\noindent\textbf{Step 2. The type II case and conclusion.}
Assume that the blow-up is type II.
By Theorem \ref{t1.7}, we have $n\ge 2+4/m+4/\sqrt m$, and in particular $n>4/m$.
Since \eqref{eq:1.13} fails, \eqref{eq:5.2} gives a sequence $t_j\to T$ such that $\lambda_j^{2/m}w(0,t_j)\to\infty$, where $\lambda_j:=\sqrt{T-t_j}$.
For fixed $y>0$, it follows from \eqref{eq:1.11}, \eqref{eq:3.12} and \eqref{eq:5.2} that there exists $C_2>0$ independent of $y$ and $j$ such that
\[
w_{\lambda_j}(y,-1)=\lambda_j^{\frac2m}w(\lambda_j y,t_j)
\ge C_2\left(n^{-m}\lambda_j^{-2}w^{-m}(0,t_j)+y^2\right)^{-\frac1m}
\]
for large $j$.
Since $\lambda_j^{-2}w^{-m}(0,t_j)\to0$, letting $j\to\infty$ and using \eqref{eq:9.2}--\eqref{eq:9.3} gives $\Psi(y)\ge C_2y^{-2/m}$, which, together with \eqref{eq:5.5}, entails that
\begin{equation}\label{eq:9.4}
C_2y^{-\frac2m}\le\Psi(y)\le C_3y^{-\frac2m},\qquad y>0,
\end{equation}
where $C_3:=C_1/n$.
Substituting \eqref{eq:9.3} into \eqref{eq:5.5} yields
\begin{equation}\label{eq:9.5}
\Psi''+\left(\frac{n+1}{y}-\frac y2\right)\Psi'
-\frac1m\Psi+\Psi(n\Psi+y\Psi')^m=0,\qquad y>0.
\end{equation}
Setting $\xi:=\log y$ and $h(\xi):=y^{2/m}\Psi(y)$, we obtain from \eqref{eq:5.5} and \eqref{eq:9.4} that
\[
C_2\le h\le C_3,\qquad
0\le\left(n-\frac2m\right)h+h'=y^{\frac2m}Q(y,-1)\le nh,
\]
and in particular $h'$ is bounded on $\mathbb R$.
By \eqref{eq:1.14}, \eqref{eq:9.5} becomes
\begin{equation}\label{eq:9.6}
h''+\left(n-\frac4m-\frac{e^{2\xi}}2\right)h'
+h\left(\left(\left(n-\frac2m\right)h+h'\right)^m-L_*^m\right)=0,
\qquad \xi\in\mathbb R.
\end{equation}
Motivated by the proof of \cite[Lemma 8.5]{CS2026} for the stationary equation, we consider the energy
\begin{equation}\label{eq:9.7}
E(\xi):=\frac12(h')^2+F\bigl(h(\xi)\bigr),\qquad
F(z):=\frac{\left(n-\frac2m\right)^m}{m+2}z^{m+2}-\frac{L_*^m}{2}z^2.
\end{equation}
From \eqref{eq:1.14} and \eqref{eq:7.2}, $(n-2/m)W_*(1)=L_*$, whence $F'(z)=(n-2/m)^mz\bigl(z^m-W_*^m(1)\bigr)$.
Thus $F'<0$ on $(0,W_*(1))$ and $F'>0$ on $(W_*(1),\infty)$, so $E(\xi)\ge F(W_*(1))$ on $\mathbb R$, with equality if and only if $h(\xi)=W_*(1)$ and $h'(\xi)=0$.
Fix $\xi_0\in\mathbb R$ such that $e^{2\xi_0}=n-4/m$.
Differentiating \eqref{eq:9.7} and using \eqref{eq:9.6}, $n>4/m$, $(n-2/m)h+h'\ge0$ and the monotonicity of $z^m$ for $z\ge0$, one obtains
\begin{equation}\label{eq:9.8}
\begin{aligned}
E'&=-\left(n-\frac4m-\frac{e^{2\xi}}2\right)(h')^2
-hh'\left(\left(\left(n-\frac2m\right)h+h'\right)^m-\left(n-\frac2m\right)^m h^m\right)\\
&\le -\frac12\left(n-\frac4m\right)(h')^2,\qquad \xi\le\xi_0.
\end{aligned}
\end{equation}
Since $E$ is bounded and nonincreasing on $(-\infty,\xi_0]$, it has a finite limit as $\xi\to-\infty$.
To find this limit, let $\xi_j\to-\infty$ and set $h_j(\xi):=h(\xi_j+\xi)$.
From \eqref{eq:9.6} and the boundedness of $h$ and $h'$, $h_j''$ is uniformly bounded on $[-R,R]$ for every $R>0$.
Hence, along a subsequence, $h_j$ converges in $C^1_{\rm loc}(\mathbb R)$ to a function $\bar h\in C^1(\mathbb R)$ with $C_2\le\bar h\le C_3$ and $0\le(n-2/m)\bar h+\bar h'\le n\bar h$.
Using \eqref{eq:9.6} and letting $j\to\infty$, we obtain $h_j\to\bar h$ in $C^2_{\rm loc}(\mathbb R)$, and $\bar h$ satisfies
\begin{equation}\label{eq:9.9}
\bar h''+\left(n-\frac4m\right)\bar h'
+\bar h\left(\left(\left(n-\frac2m\right)\bar h+\bar h'\right)^m-L_*^m\right)=0,
\qquad \xi\in\mathbb R.
\end{equation}
Moreover,
\begin{equation}\label{eq:9.10}
\bar E(\xi):=\frac12(\bar h')^2+F\bigl(\bar h(\xi)\bigr)
=\lim_{j\to\infty}E(\xi_j+\xi)
=\lim_{\eta\to-\infty}E(\eta),
\qquad \xi\in\mathbb R,
\end{equation}
is constant.
Differentiating \eqref{eq:9.10} and using \eqref{eq:9.9} as in \eqref{eq:9.8}, one obtains
\[
0=-\left(n-\frac4m\right)(\bar h')^2
-\bar h\bar h'\left(\left(\left(n-\frac2m\right)\bar h+\bar h'\right)^m-\left(n-\frac2m\right)^m\bar h^m\right)
\le-\left(n-\frac4m\right)(\bar h')^2.
\]
Since $n>4/m$, this implies $\bar h'\equiv0$, so $\bar h$ is constant.
From \eqref{eq:9.9} and $\bar h\ge C_2>0$, it follows that $\bar h\equiv L_*/(n-2/m)=W_*(1)$, whence $\lim_{\xi\to-\infty}E(\xi)=\bar E(0)=F(W_*(1))$.
As $E\ge F(W_*(1))$ and $E$ is nonincreasing on $(-\infty,\xi_0]$, we get $E(\xi)=F(W_*(1))$, and hence $h(\xi)=W_*(1)$, for all $\xi\le\xi_0$.
By local uniqueness for \eqref{eq:9.6} near $(h,h')=(W_*(1),0)$ and a continuation argument, $h\equiv W_*(1)$ on $\mathbb R$.
Thus $\Psi\equiv W_*$, which, together with \eqref{eq:7.2} and \eqref{eq:9.3}, gives $V(\cdot,s)=W_*$ for all $s<0$.
Letting $s\to0^-$ and using \eqref{eq:1.14}, \eqref{eq:7.2} and \eqref{eq:9.1}, one concludes that $L=L_*$.
Hence \textup{(i)} implies \textup{(ii)}, which completes the equivalence of \textup{(i)}--\textup{(iii)}.
It remains to show that the limit in \eqref{eq:1.15} exists in $(0,\infty)$ when the blow-up is type I.
For $0<\lambda\le\sqrt{T/4}$ and $-2\le s\le-1/2$, we have $T/2\le T+\lambda^2s<T$, so \eqref{eq:1.13}, \eqref{eq:3.7}, \eqref{eq:3.12} and \eqref{eq:5.2} yield $0\le u_\lambda\le nw_\lambda\le C_4$ on $[0,\infty)\times[-2,-1/2]$ for some $C_4>0$ independent of $\lambda$.
By Remark \ref{r3.3}, $w_\lambda$ solves $\partial_s w_\lambda-\tilde\Delta w_\lambda=w_\lambda u_\lambda^m$ in $\mathbb R^{n+2}\times(-T/\lambda^2,0)$.
Interior parabolic $L^p$ estimates \cite[Theorem 48.1(i)]{QS2007} with $p>n+4$ and parabolic Sobolev embedding \cite[Ch. II, Lemma 3.3]{LSU1968} on $B_2\times(-2,-1/2)\subset\mathbb R^{n+2}\times(-\infty,0)$ yield uniform $C^{1+\alpha,(1+\alpha)/2}(\overline B_1\times[-3/2,-3/4])$ bounds for $w_\lambda$ with some $\alpha\in(0,1)$ and all $0<\lambda\le\sqrt{T/4}$.
In particular, $\{w_\lambda(\cdot,-1)\}_{0<\lambda\le\sqrt{T/4}}$ is uniformly bounded and equicontinuous on $[0,1]$.
By the Arzel\`a--Ascoli theorem, every sequence $\lambda_j\to0^+$ has a subsequence along which $w_{\lambda_j}(\cdot,-1)$ converges uniformly on $[0,1]$.
From \eqref{eq:9.2}--\eqref{eq:9.3}, this limit coincides with $\Psi$ on $(0,1]$.
Hence, by continuity, $\Psi(0):=\lim_{y\to0^+}\Psi(y)\in[0,\infty)$ exists and $w_\lambda(0,-1)\to\Psi(0)$ as $\lambda\to0^+$.
Taking $\lambda=\sqrt{T-t}$ and using \eqref{eq:5.2}, we obtain
\[
\lim_{t\to T}(T-t)^{\frac1m}\|u(\cdot,t)\|_{L^\infty(\mathbb R^n)}
=\lim_{t\to T}(T-t)^{\frac1m}nw(0,t)=n\Psi(0)\in(0,\infty),
\]
where positivity follows from \eqref{eq:7.4}.
This completes the proof.
\end{proof}

We next prove Theorem \ref{t1.11}.
\begin{proof}[Proof of Theorem \ref{t1.11}]
Let $(w_\lambda,u_\lambda)$ and $(V,Q)$ be as in Step 1 of the proof of Theorem \ref{t1.8}.
By \eqref{eq:1.12} and \eqref{eq:3.4}, for every compact set $E\subset\mathbb R^n\times(-\infty,0)$, there exist $c_E,C_E>0$ such that $c_E\le u_\lambda,w_\lambda\le C_E$ on $E$ for all sufficiently small $\lambda>0$.
As in Step 2 of the proof of Theorem \ref{t1.7}, it follows from \eqref{eq:7.11}, interior parabolic $L^p$ and Schauder estimates that every sequence $\lambda_j\to0^+$ has a subsequence such that $(w_{\lambda_j},u_{\lambda_j})\to(\bar V,\bar Q)$ in $C^{2,1}_{\rm loc}(\mathbb R^n\times(-\infty,0))$.
From \eqref{eq:9.2}, $(\bar V,\bar Q)=(V,Q)$ for $y>0$.
Hence, by continuity, $(\bar V(0,s),\bar Q(0,s))=\lim_{y\to0^+}(V(y,s),Q(y,s))$ for $s<0$, so $(\bar V,\bar Q)$ is independent of the sequence $\lambda_j$.
Therefore $(V,Q)$ extends to $C^{2,1}(\mathbb R^n\times(-\infty,0))$ and $(w_\lambda,u_\lambda)\to(V,Q)$ in $C^{2,1}_{\rm loc}(\mathbb R^n\times(-\infty,0))$ as $\lambda\to0^+$.
Let $\widetilde v(y,s):=-\int_0^y zV(z,s)\,dz$, so that $\Delta\widetilde v+Q=0$ on $\mathbb R^n\times(-\infty,0)$ by \eqref{eq:5.5}.
Passing to the limit in \eqref{eq:5.27} for $(w_\lambda,u_\lambda)$ then shows that $(Q,\widetilde v)$ solves \eqref{eq:1.1} on $\mathbb R^n\times(-\infty,0)$.
Thanks to \eqref{eq:5.5} and \eqref{eq:9.3}, we have
\[
Q(y,s)=(-s)^{-\frac1m}\Phi\left(\frac{y}{\sqrt{-s}}\right),
\qquad \Phi(y):=Q(y,-1)=n\Psi(y)+y\Psi'(y).
\]
From Step 1 of the proof of Theorem \ref{t1.8}, $\Phi$ is uniquely determined by $L$ for fixed $n$ and $m$.
In view of Proposition \ref{p3.1} and \eqref{eq:1.12}, $\Phi$ is nonincreasing on $[0,\infty)$ and satisfies $c(1+y^2)^{-1/m}\le\Phi(y)\le C(1+y^2)^{-1/m}$ for $y\ge0$.
Thus $\Phi$ is positive and nonconstant.
Moreover, using \eqref{eq:9.2} and Theorem \ref{t1.6}, we obtain
\[
\lim_{z\to\infty}z^{\frac2m}\Phi(z)=\lim_{z\to\infty}Q(1,-z^{-2})=Q(1,0)=\lim_{\lambda\to0^+}\lambda^{\frac2m}U(\lambda)=L.
\]
Define $K:=([0,1]\times\{-1\})\cup(\{1\}\times[-1,0])$.
Since $u_\lambda\to Q$ in $C^{2,1}_{\rm loc}(\mathbb R^n\times(-\infty,0))$ and locally uniformly in $(0,\infty)\times(-\infty,0]$ by \eqref{eq:9.2}, we have $u_\lambda\to Q$ uniformly on $K$.
Moreover, as $\Phi>0$ on $[0,\infty)$ and $Q(1,0)=L>0$, we have $\min_{(y,s)\in K}Q(y,s)>0$.
For $t<T$, taking $\lambda=\max\{|x|,\sqrt{T-t}\}$ and $(y,s)=(|x|/\lambda,(t-T)/\lambda^2)\in K$, we get
\[
\frac{u(x,t)}{(T-t)^{-1/m}\Phi(|x|/\sqrt{T-t})}
=\frac{u_\lambda(y,s)}{Q(y,s)}\to1
\qquad\text{as }(x,t)\to(0,T),\quad t<T.
\]
\end{proof}

\begin{remark}\label{r7.1}
\rm
For $m=1$ and $n\ge11$, $L$ determines the blow-up type but not the type II blow-up rate.
Indeed, for each integer $l\ge2$, we can choose a solution in \cite[Theorem 1.1]{HQSW2026} with initial data satisfying \eqref{eq:1.3} such that
\[
u(0,t)=(1+o(1))c_l(T-t)^{-\frac{2l}{\gamma}}
\qquad\text{as }t\to T,
\]
where $c_l>0$ and $\gamma:=(n-2-\sqrt{(n-2)(n-10)})/2$.

We first verify that $u_0$ can be chosen to satisfy \eqref{eq:1.3}.
The unknown in \cite[(1.2)]{HQSW2026} is $w$ in \eqref{eq:3.4}, and $u=nw+rw_r$ by \eqref{eq:3.10}.
Let $W_1$ be the normalized stationary solution in \cite[(2.3)]{HQSW2026}, and define $U_1:=nW_1+rW_1'$.
From \eqref{eq:7.1} and \cite[Lemma 2.1 and Remark 1.1]{HQSW2026}, we have
\[
-U_1'(r)=rW_1(r)U_1(r)\ge cr(1+r^2)^{-2},\qquad r>0.
\]
As in \cite[Remark 1.1 and Definition 3.1]{HQSW2026}, we take the initial error $\epsilon_0=0$.
Then $w_0=W_1+P$, where $P$ is the localized correction in \cite[(2.33)]{HQSW2026}.
Let $N$ be the largest index in this expansion and choose $\eta>0$ such that $2N\eta<(1+\eta)\gamma$.
Define $b:=b_1(s_0)$, $B:=b^{-(1+\eta)/2}$ and $g:=nP+rP'$.
Then $c_0 s_0^{-1}\le b\le C_0 s_0^{-1}$ and $|b_k(s_0)|\le Cb^k$ by \cite[Remark 1.1 and Definition 3.1]{HQSW2026}.
Using \eqref{eq:3.11} and \cite[(1.6), Definitions 2.1--2.2, Lemma 2.6 and Proposition 2.1(ii)]{HQSW2026}, we obtain
\[
|g'(r)|\le
\begin{cases}
Cbr,&0<r\le1,\\
Cr^{-3}\displaystyle\sum_{k=1}^N b^k r^{2k-\gamma},
&1\le r\le2B,\\
0,&r\ge2B.
\end{cases}
\]
Since $2<\gamma\le3$, the sum is bounded by $C(b+b^{(1+\eta)\gamma/2-N\eta})=o(1)$ as $s_0\to\infty$.
Hence, for sufficiently large $s_0$, we have $u_{0,r}=U_1'+g'<0$ on $(0,\infty)$ for every admissible choice of the unstable parameters.
Together with $\lim_{r\to\infty}u_0(r)=0$, \cite[Proposition 5.2]{HQSW2026} gives initial data $u_0$ satisfying \eqref{eq:1.3}.
In view of \cite[Remark 1.1 and Section 3.2]{HQSW2026}, we have $u\ge0$ and $u\in C([0,T_0],L^\infty(\mathbb R^n))$ for every $T_0\in(0,T)$.
As $u_0\in C(\mathbb R^n)$ and $\lim_{r\to\infty}u_0(r)=0$, we obtain $\lim_{t\to0}\|u(\cdot,t)-S(t)u_0\|_{L^\infty(\mathbb R^n)}=0$.
Moreover, from $W_1(0)=1$, \eqref{eq:3.10} and \cite[Theorem 1.1]{HQSW2026}, we have
$u(0,t)=nw(0,t)=(1+o(1))n\lambda(t)^{-2}$ with
$\lambda(t)=(1+o(1))a_l(T-t)^{l/\gamma}$ as $t\to T$ for some $a_l>0$.
It follows from Proposition \ref{p3.1} and \eqref{eq:3.2} that the maximal existence time is $T$.
Finally, because $2l>\gamma$, the blow-up is type II, and Theorem \ref{t1.8} gives $L=2(n-2)$ for every such solution.
\end{remark}

\section{Time Monotonicity and Type I Blow-up: Proof of Theorem \ref{t1.9}}\label{S9}

Inspired by \cite[Theorem 23.5]{QS2007} for the semilinear heat equation, we prove Theorem \ref{t1.9} by deriving a lower bound for $w_t$ and integrating in time.

\begin{proof}[Proof of Theorem \ref{t1.9}]
Assume for contradiction that the blow-up is type II.
By Theorem \ref{t1.7}, we have
\begin{equation}\label{eq:10.1}
n\ge2+\frac4m+\frac4{\sqrt m}>2+\frac4m.
\end{equation}

\noindent\textbf{Step 1. Positivity of $w_t$ and asymptotic behavior of the coefficients.}
Define the linear parabolic operator
\begin{equation}\label{eq:10.2}
\mathcal P\phi:=\phi_t-\phi_{rr}
-\left(\frac{n+1}{r}+mrwu^{m-1}\right)\phi_r
-\left(u^m+mnwu^{m-1}\right)\phi.
\end{equation}
Then \eqref{eq:7.6} reads $\mathcal P w_t=0$.
By \eqref{eq:1.16}, $w_t\ge0$ on $[0,R_0]\times[t_0,T)$.
Since $w(0,t)\to\infty$ as $t\to T$ by \eqref{eq:5.2}, there exists $t'\in(t_0,T)$ such that $w_t(0,t')>0$.
Fix $t_1\in(t',T)$.
Viewing $w_t$ as a smooth radial solution in $B_{R_0}\times(t_0,T)\subset\mathbb R^{n+2}\times(0,T)$ by Remark \ref{r3.3}, we obtain from the strong maximum principle that
\begin{equation}\label{eq:10.3}
w_t(r,t)>0,\qquad 0\le r<R_0,\quad t_1\le t<T.
\end{equation}
For any fixed $0<R<\min\{R_0/2,1/2\}$, it follows from \eqref{eq:5.1} that the coefficients of $\mathcal P$ in \eqref{eq:10.2} are bounded on $[R/2,3R/2]\times[t_1,T)$.
Set $f(r):=(r-R/2)^2(3R/2-r)^2$.
Then $f>0$ on $(R/2,3R/2)$, with $f=f'=0$ and $f''=2R^2>0$ at $r=R/2$ and $r=3R/2$.
Hence, by the boundedness of the coefficients of $\mathcal P$, there exists $k>0$ such that
\[
\mathcal P\left(e^{-k(t-t_1)}f(r)\right)\le0,
\qquad \frac R2<r<\frac{3R}{2},\quad t_1<t<T.
\]
By \eqref{eq:10.3}, we can find $\delta_0>0$ such that $\delta_0 f(r)\le w_t(r,t_1)$ for $R/2\le r\le 3R/2$.
As $f(R/2)=f(3R/2)=0$, the comparison principle on $[R/2,3R/2]\times[t_1,S]$ for arbitrary $S\in(t_1,T)$ gives
\[
w_t(R,t)\ge\frac{\delta_0 R^4}{16}e^{-k(t-t_1)}
\ge\frac{\delta_0 R^4}{16}e^{-k(T-t_1)},
\qquad t_1\le t<T.
\]
Consequently,
\begin{equation}\label{eq:10.4}
\inf_{t_1\le t<T}w_t(R,t)>0.
\end{equation}
Next, since the blow-up is type II, Theorem \ref{t1.8} yields $L=L_*$.
By Step 1 of the proof of Theorem \ref{t1.8}, the limit in \eqref{eq:9.2} is $(V,Q)=(W_*,L_*y^{-2/m})$.
Fix $a>0$.
Taking $\lambda=r$, $y=1$ and $s=(t-T)/r^2\in[-a^{-2},0)$ in \eqref{eq:9.2} and using \eqref{eq:1.14} and \eqref{eq:7.2}, one obtains
\begin{equation}\label{eq:10.5}
r^{\frac2m}w(r,t)=\frac{L_*}{n-\frac2m}+o(1),\qquad
r^{\frac2m}u(r,t)=L_*+o(1),\qquad\text{as }r\to0,
\end{equation}
uniformly for $t\in(0,T)$ with $r\ge a\sqrt{T-t}$.
Combining \eqref{eq:10.5} with $L_*^m=(2/m)(n-2/m)$ from \eqref{eq:1.14}, we get
\begin{equation}\label{eq:10.6}
mr^2wu^{m-1}=2+o(1),\qquad
r^2\left(u^m+mnwu^{m-1}\right)=2n+L_*^m+o(1),\qquad\text{as }r\to0,
\end{equation}
uniformly for $t\in(0,T)$ with $r\ge a\sqrt{T-t}$.

\noindent\textbf{Step 2. Construction of a subsolution.}
It follows from \eqref{eq:1.14} that
\[
\frac2m\left(n-2-\frac2m\right)=L_*^m-\frac4m<L_*^m.
\]
In view of \eqref{eq:10.1}, we have $2+2/m<(n+2)/2$.
Hence, by continuity, one can find $p$ and $\eta$ such that
\begin{equation}\label{eq:10.7}
2+\frac2m<p<\frac{n+2}{2},\qquad (p-2)(n-p)<L_*^m,\qquad
0<\eta<n+2-2p.
\end{equation}
Let $\chi\in C^\infty([0,\infty))$ satisfy $0\le\chi\le1$, $\chi=1$ on $[0,1]$ and $\chi=0$ on $[2,\infty)$.
For $K>1$ and $a>0$ to be chosen later, define
\begin{equation}\label{eq:10.8}
H(r,t):=r^{-p}\left(1-y^{-\eta}\chi\left(\frac yK\right)\right),
\qquad y:=\frac{r}{a\sqrt{T-t}}\ge1.
\end{equation}
Then $H=0$ at $r=a\sqrt{T-t}$ and $H=r^{-p}$ for $r\ge2Ka\sqrt{T-t}$.
For fixed $K>1$ and $a>0$, we consider $t_1<t<T$ with $r\ge a\sqrt{T-t}$ in the following estimates.
For $1\le y\le K$, we have $H(r,t)=r^{-p}(1-y^{-\eta})$.
Using $r^2y_t=a^2y^3/2$, \eqref{eq:10.2} and \eqref{eq:10.6}, one obtains
\begin{equation}\label{eq:10.9}
\begin{aligned}
r^{p+2}\mathcal P H
={}&\bigl((p-2)(n-p)-L_*^m\bigr)\left(1-y^{-\eta}\right)\\
&-\eta(n+2-2p-\eta)y^{-\eta}
+\frac{\eta a^2}{2}y^{2-\eta}+o(1),\qquad\text{as }r\to0,
\end{aligned}
\end{equation}
uniformly for $1\le y\le K$.
By \eqref{eq:10.7}, the sum of the first two terms on the right-hand side of \eqref{eq:10.9} is bounded above by $-\min\{L_*^m-(p-2)(n-p),\,\eta(n+2-2p-\eta)\}<0$, which is independent of $K$ and $a$.
For $K\le y\le2K$, there exists $C_7>0$ independent of $K$ and $a$ such that
\[
\sum_{i=0}^2 y^i\left|\frac{d^i}{dy^i}
\left(y^{-\eta}\chi\left(\frac yK\right)\right)\right|\le C_7K^{-\eta}.
\]
Hence, from \eqref{eq:10.2}, \eqref{eq:10.6} and $r^2y_t=a^2y^3/2$, we have
\[
r^{p+2}\mathcal P H=(p-2)(n-p)-L_*^m
+O\left(K^{-\eta}\right)+O\left(a^2K^{2-\eta}\right)+o(1),\qquad\text{as }r\to0,
\]
uniformly for $K\le y\le2K$.
For $y\ge2K$, we have $H(r,t)=r^{-p}$, so \eqref{eq:10.2} and \eqref{eq:10.6} give
\[
r^{p+2}\mathcal P H=(p-2)(n-p)-L_*^m+o(1),\qquad\text{as }r\to0,
\]
uniformly for $y\ge2K$.
In view of \eqref{eq:10.7} and \eqref{eq:10.9}, we first choose $K>1$ sufficiently large so that the $O(K^{-\eta})$ term is small compared with $L_*^m-(p-2)(n-p)$, and then choose $a>0$ sufficiently small to control the terms involving $a^2$ on $1\le y\le2K$.
Finally, taking $0<R<\min\{R_0/2,1/2\}$ sufficiently small yields
\begin{equation}\label{eq:10.10}
\mathcal P H<0,\qquad a\sqrt{T-t}<r<R,\quad t_1<t<T.
\end{equation}

\noindent\textbf{Step 3. Comparison and conclusion.}
Fix $t_2\in(t_1,T)$ such that $a\sqrt{T-t_2}<R$, and consider the domain
\[
\Omega:=\left\{(r,t): a\sqrt{T-t}<r<R,\quad t_2<t<T\right\}.
\]
In view of \eqref{eq:10.8}, $H=0$ at $r=a\sqrt{T-t}$ and $0\le H(r,t)\le r^{-p}$ for $a\sqrt{T-t}\le r\le R$ and $t_2\le t<T$.
From \eqref{eq:10.3} and \eqref{eq:10.4}, we have $\min_{a\sqrt{T-t_2}\le r\le R}w_t(r,t_2)>0$ and $\inf_{t_1\le t<T}w_t(R,t)>0$.
Hence there exists $\delta>0$ such that $w_t\ge\delta H$ on the parabolic boundary of $\Omega$.
Fix any $S\in(t_2,T)$ and set $\Omega_S:=\{(r,t)\in\Omega: t<S\}$.
On $\overline\Omega_S$, one has $r\ge a\sqrt{T-S}>0$, so the coefficients of $\mathcal P$ in \eqref{eq:10.2} are continuous and bounded.
Choose $\gamma>\sup_{(r,t)\in\Omega_S}(u^m+mnwu^{m-1})$ and define $Z(r,t):=e^{-\gamma t}\bigl(w_t(r,t)-\delta H(r,t)\bigr)$.
By \eqref{eq:7.6}, \eqref{eq:10.2} and \eqref{eq:10.10}, we have
\begin{equation}\label{eq:10.11}
Z_t-Z_{rr}-\left(\frac{n+1}{r}+mrwu^{m-1}\right)Z_r
+\left(\gamma-u^m-mnwu^{m-1}\right)Z
=-\delta e^{-\gamma t}\mathcal P H>0
\end{equation}
for $a\sqrt{T-t}<r<R$ and $t_2<t\le S$.
Suppose that $\min_{(r,t)\in\overline\Omega_S}Z(r,t)<0$.
As $Z\ge0$ on the parabolic boundary of $\Omega_S$, this minimum is attained at some $(r_*,t_*)$ with $a\sqrt{T-t_*}<r_*<R$ and $t_2<t_*\le S$.
At $(r_*,t_*)$, one has $Z<0$, $Z_t\le0$, $Z_r=0$ and $Z_{rr}\ge0$, contradicting \eqref{eq:10.11}.
Thus $w_t\ge\delta H$ on $\overline\Omega_S$.
Since $S\in(t_2,T)$ is arbitrary and $\delta$ is independent of $S$, it follows that
\begin{equation}\label{eq:10.12}
w_t(r,t)\ge\delta H(r,t),\qquad a\sqrt{T-t}\le r\le R,\quad t_2\le t<T.
\end{equation}
For sufficiently small $r\in(0,R)$, we have $t_r:=T-r^2/(2Ka)^2\ge t_2$ and $H(r,t)=r^{-p}$ for $t_r\le t<T$ by \eqref{eq:10.8}.
Integrating \eqref{eq:10.12} over $(t_r,S)$ for $S\in(t_r,T)$ and letting $S\to T^-$, one obtains from Proposition \ref{p3.1}, \eqref{eq:3.4} and \eqref{eq:6.1} that
\[
W(r)\ge\int_{t_r}^T w_t(r,t)\,dt
\ge\frac{\delta}{(2Ka)^2}r^{2-p}.
\]
Since $p>2+2/m$ by \eqref{eq:10.7}, this contradicts the upper bound $r^{2/m}W(r)\le C_6$ in \eqref{eq:6.14}.
Therefore the blow-up is type I.
\end{proof}

\begin{proof}[Proof of Corollary \ref{c1.10}]
By Proposition \ref{p3.6}, condition \eqref{eq:1.10} implies \eqref{eq:3.40}, and hence \eqref{eq:1.16} holds.
The result then follows from Theorems \ref{t1.9} and \ref{t1.2}\textup{(ii)}.
\end{proof}

\section{Appendix. Proof of Proposition \ref{p3.1}}\label{S7}

\begin{proof}
\noindent\textbullet\ \textit{Local existence and regularity in $\mathbb R^n$.}
For radial solutions, integration of the second equation in \eqref{eq:1.1} gives (see \cite[Appendix]{CS2026}) $-v_r(r,t)=r^{1-n}\int_0^r s^{n-1}u(s,t)\,ds=r\mathcal A(u)(r,t)$ for $r=|x|>0$, where $\mathcal A(f)(r)=\int_0^1 s^{n-1}f(sr)\,ds$. Hence the first equation becomes
\begin{equation}\label{eq:8.1}
u_t-\Delta u=\nabla\cdot\bigl(x\mathcal A(u)u^m\bigr)=u^{m+1}+mr\mathcal A(u)u^{m-1}u_r.
\end{equation}
Let $\ell=\lim_{r\to\infty}u_0(r)$. By standard radial mollification and cutoff of $u_0-\ell$, we obtain smooth radial nonincreasing functions $f_j$ such that $\ell\le f_j\le\|u_0\|_{L^\infty(\mathbb R^n)}$, $f_j=\ell$ outside $B_{2j}$, $f_j\to u_0$ in $L^1_{\rm loc}(\mathbb R^n)$, and $\|f_j\|_{L^1(\mathbb R^n)}\le\|u_0\|_{L^1(\mathbb R^n)}$ whenever $u_0\in L^1(\mathbb R^n)$.
For $j\ge1$, let $H_j\in C^\infty(\mathbb R)$ satisfy $H_j(s)=(s+j^{-1})^m-j^{-m}$ for $s\ge0$, and consider on $B_{3j}$ the regularized problem
\begin{equation}\label{eq:8.2}
(u_j)_t=\Delta u_j+\nabla\cdot\bigl(x\mathcal A(u_j)H_j(u_j)\bigr),\qquad u_j(\cdot,0)=f_j,\qquad u_j|_{\partial B_{3j}}=h_j(t),
\end{equation}
where $h_j'=h_jH_j(h_j)$ and $h_j(0)=\ell$. Rewriting the PDE in \eqref{eq:8.2} as
\begin{equation}\label{eq:8.3}
(u_j)_t=\Delta u_j+\mathcal A(u_j)H_j'(u_j)x\cdot\nabla u_j+u_jH_j(u_j),
\end{equation}
we see that the lower order terms are locally Lipschitz from radial $C^1(\overline B_{3j})$ to $C(\overline B_{3j})$. Moreover, for bounded $u_j$, they grow at most linearly in $\|\nabla u_j\|_{L^\infty(B_{3j})}$. Denoting the Dirichlet heat semigroup on $B_{3j}$ by $E_j(t)$, the kernel gradient bound in \cite[Theorem 3.1(c)]{EO2019} yields
\[
\|\nabla E_j(t)g\|_{L^\infty(B_{3j})}\le C_jt^{-\frac12}\|g\|_{L^\infty(B_{3j})},\qquad 0<t\le1.
\]
After subtracting $h_j(t)$, a standard fixed point argument in $C^1(\overline B_{3j})$ combined with Gr\"onwall's inequality and parabolic regularity gives a unique radial classical solution $u_j$ of \eqref{eq:8.2}, continuable as long as $u_j$ and $h_j$ remain bounded. Here compatibility at $t=0$ follows from $f_j=\ell$ near $\partial B_{3j}$.
Let $Y$ be the solution of the initial value problem
\[
\begin{cases}
Y'=(Y+1)^{m+1},\\
Y(0)=\|u_0\|_{L^\infty(\mathbb R^n)}.
\end{cases}
\]
Since $sH_j(s)\le(s+1)^{m+1}$ for $s\ge0$ and $\ell\le\|u_0\|_{L^\infty(\mathbb R^n)}$, we have $\ell\le h_j\le Y$, and the comparison principle applied to \eqref{eq:8.3} yields $h_j(t)\le u_j(x,t)\le Y(t)$. Consequently, all $u_j$ exist on $[0,\tau_0]$ with $\tau_0=1/\left(2m(\|u_0\|_{L^\infty(\mathbb R^n)}+1)^m\right)$ and satisfy
\begin{equation}\label{eq:8.4}
\ell\le u_j(x,t)\le 2\bigl(\|u_0\|_{L^\infty(\mathbb R^n)}+1\bigr),\qquad x\in\overline B_{3j},\quad 0\le t\le\tau_0.
\end{equation}
To prove radial monotonicity, using $(r\mathcal A(u_j))_r=u_j-(n-1)\mathcal A(u_j)$ and differentiating \eqref{eq:8.3} in $r>0$, we obtain
\begin{equation}\label{eq:8.5}
\begin{aligned}
(u_j)_{rt}={}&(u_j)_{rrr}+\left(\frac{n-1}{r}+r\mathcal A(u_j)H_j'(u_j)\right)(u_j)_{rr}\\
&+\left(-\frac{n-1}{r^2}+H_j(u_j)+\bigl(2u_j-(n-1)\mathcal A(u_j)\bigr)H_j'(u_j)+r\mathcal A(u_j)H_j''(u_j)(u_j)_r\right)(u_j)_r,
\end{aligned}
\end{equation}
where $(u_j)_r\le0$ at $t=0$, $(u_j)_r(0,t)=0$ by symmetry, and $(u_j)_r(3j,t)\le0$ since $u_j\ge h_j$ with equality on $\partial B_{3j}$. Owing to the boundedness of $u_j$, $(u_j)_r$ and $H_j''(u_j)$ on $\overline B_{3j}\times[0,\tau_0]$, the coefficient of $(u_j)_r$ in \eqref{eq:8.5} is bounded above there, and the maximum principle applied to $e^{-\lambda t}(u_j)_r$ for large $\lambda>0$ yields $(u_j)_r\le0$.
By \eqref{eq:8.4}, on every cylinder $Q:=\overline B_R\times[\delta,\tau_0-\delta]$ with $R>0$ and $\delta\in(0,\tau_0/2)$, the terms $\mathcal A(u_j)H_j'(u_j)x$ and $u_jH_j(u_j)$ in \eqref{eq:8.3} are uniformly bounded for all sufficiently large $j$. It follows from interior parabolic $L^p$ estimates \cite[Theorem 48.1(i)]{QS2007} and parabolic Sobolev embedding \cite[Ch. II, Lemma 3.3]{LSU1968} that $u_j$ are uniformly bounded in $W^{2,1}_p(Q)$, and hence in $C^{1+\alpha,(1+\alpha)/2}(Q)$, for some $p>n+2$ and $\alpha\in(0,1)$. By its integral definition, $\mathcal A(u_j)$ enjoys the same uniform bound in $C^{1+\alpha,(1+\alpha)/2}(Q)$. For $m\ge1$, $H_j$ and $H_j'$ are uniformly H\"older continuous on bounded intervals of $[0,\infty)$, so $\mathcal A(u_j)H_j'(u_j)x$ and $u_jH_j(u_j)$ are uniformly bounded in $C^{\beta,\beta/2}(Q)$ for some $\beta\in(0,1)$. Interior Schauder estimates \cite[Theorem 48.2(i) and Remark 48.3(i)]{QS2007} then show that $u_j$ are uniformly bounded in $C^{2+\beta,1+\beta/2}(Q)$ for every such $Q$. As $H_j(s)\to s^m$ in $C^1_{\rm loc}([0,\infty))$, a diagonal subsequence converges in $C^{2,1}_{\rm loc}(\mathbb R^n\times(0,\tau_0))$ to a radial classical solution $u$ of \eqref{eq:8.1} on $\mathbb R^n\times(0,\tau_0)$ with $u_r\le0$ and the same bounds as in \eqref{eq:8.4}. Setting $v(r,t)=-\int_0^r s\mathcal A(u)(s,t)\,ds$ gives $v\in C^{2,0}(\mathbb R^n\times(0,\tau_0))$ solving $-\Delta v=u$.

\noindent\textbullet\ \textit{Initial trace and positivity.}
For any $\chi\in C_c^\infty(\mathbb R^n)$ and large $j$, multiplying \eqref{eq:8.2} by $\chi$ yields
\[
(\partial_t-\Delta)(\chi u_j)
=\nabla\cdot\bigl(\chi x\mathcal A(u_j)H_j(u_j)-2u_j\nabla\chi\bigr) +u_j\Delta\chi-\mathcal A(u_j)H_j(u_j)x\cdot\nabla\chi.
\]
By \eqref{eq:8.4}, the vector field inside the divergence and the remaining scalar terms are uniformly bounded in $j$. Applying the heat kernel gradient estimate to the divergence term leads to
\[
\|\chi u_j(\cdot,t)-S(t)(\chi f_j)\|_{L^\infty(\mathbb R^n)}\le C_\chi(\sqrt t+t),\qquad 0<t<\tau_0.
\]
Letting $j\to\infty$, taking $\chi=1$ near $\overline{B}_R$, and using
the Gaussian tail of the heat kernel, we obtain
$\lim_{t\to0}\|u(\cdot,t)-S(t)u_0\|_{L^\infty(B_R)}=0$ for every $R>0$.
Given $\varepsilon>0$, choosing a continuity radius $R$ of $u_0$ with $u_0(R)<\ell+\varepsilon$ and using radial monotonicity together with $u(\cdot,t),S(t)u_0\ge\ell$, we control the difference on $\mathbb R^n\setminus B_R$ by $\varepsilon$ as $t\to0$, hence
\begin{equation}\label{eq:8.6}
\lim_{t\to0}\|u(\cdot,t)-S(t)u_0\|_{L^\infty(\mathbb R^n)}=0.
\end{equation}
In particular, $u(\cdot,t)\to u_0$ in $L^1_{\rm loc}(\mathbb R^n)$, and since $u_0\not\equiv0$, the strong maximum principle applied to \eqref{eq:8.1} gives $u>0$ for $t>0$.

\noindent\textbullet\ \textit{Uniqueness and maximal continuation.}
Let $(u_i,v_i)$, $i=1,2$, be radial classical solutions on $(0,T_i)$ with $u_i\ge0$, $u_i\in L^\infty_{\rm loc}([0,T_i);L^\infty(\mathbb R^n))$ and the initial trace \eqref{eq:8.6}. Fix $0<\tau<\min\{T_1,T_2\}$ and set $w_i=\mathcal A(u_i)$. As in Proposition \ref{p3.2},
\begin{equation}\label{eq:8.7}
nw_i+r(w_i)_r=u_i,\qquad (w_i)_t=(w_i)_{rr}+\frac{n+1}{r}(w_i)_r+w_i u_i^m,\qquad r>0.
\end{equation}
From \eqref{eq:8.6} and the existence of $\lim_{r\to0^+}u_0(r)$, both $w_i$ extend continuously to $w_i(r,0)=\mathcal A(u_0)(r)$ on $[0,\infty)\times[0,\tau]$. Applying Lemma \ref{l3.5} to \eqref{eq:8.7} in both orders gives $w_1=w_2$, and hence $u_1=u_2$ by \eqref{eq:8.7}. Since $\tau_0$ depends only on $\|u_0\|_{L^\infty(\mathbb R^n)}$, a standard continuation argument yields a maximal solution $(u,v)$ on $(0,T)$ satisfying \eqref{eq:3.2}, with $u$ uniquely determined.

\noindent\textbullet\ \textit{Conservation of mass.}
If $u_0\in L^1(\mathbb R^n)$, then $\ell=0$ and $h_j\equiv0$. Integrating \eqref{eq:8.2} over $B_{3j}$ and using the divergence theorem together with $H_j(0)=0$ and $(u_j)_r\le0$, we obtain
\[
\frac{d}{dt}\int_{B_{3j}}u_j\,dx=\int_{\partial B_{3j}}\partial_\nu u_j\,dS\le0.
\]
By Fatou's lemma and continuation, $\|u(\cdot,t)\|_{L^1(\mathbb R^n)}\le\|u_0\|_{L^1(\mathbb R^n)}$ for all $0<t<T$. Hence $|\nabla v(x,t)|\le C_S\min\{|x|,|x|^{1-n}\}$ on $\mathbb R^n\times(0,S)$ for each $S\in(0,T)$, so $u^m\nabla v\in L^\infty((0,S);L^1(\mathbb R^n))$. Integrating the variation-of-constants formula for $u$ over $\mathbb R^n$ then gives \eqref{eq:3.3}.
\end{proof}








\end{document}